\documentclass[11pt,letterpaper,leqno]{amsart}
\usepackage[OT2,OT1]{fontenc}
\usepackage{amsmath,amssymb,mathtools}
\usepackage{microtype,xurl}
\usepackage[textwidth=34pc,textheight=52pc,centering,heightrounded]{geometry}
\usepackage{enumitem}
\setlist{topsep=.5\baselineskip,itemsep=.3\baselineskip,parsep=0pt}
\allowdisplaybreaks[1]
\usepackage[hidelinks,bookmarksnumbered=true,unicode=true]{hyperref}
\newtheorem{theorem}{Theorem}[section]
\newtheorem{proposition}[theorem]{Proposition}
\newtheorem{lemma}[theorem]{Lemma}
\theoremstyle{definition}

\newtheorem{introquestion}{Question}[section]
\theoremstyle{remark}
\newtheorem{remark}[theorem]{Remark}

\newcommand{\OO}{\mathcal O}
\newcommand{\F}{\mathbb F}
\newcommand{\Z}{\mathbb Z}
\newcommand{\Q}{\mathbb Q}
\newcommand{\Fp}{\mathbb F_p}
\newcommand{\Zp}{\mathbb Z_p}
\newcommand{\Qp}{\mathbb Q_p}
\newcommand{\rhobar}{\overline\rho}
\DeclareSymbolFont{cyrletters}{OT2}{wncyr}{m}{n}
\DeclareMathSymbol{\Sha}{\mathalpha}{cyrletters}{"58}
\DeclareMathOperator{\GL}{GL}
\DeclareMathOperator{\SL}{SL}
\DeclareMathOperator{\Gal}{Gal}
\DeclareMathOperator{\Hom}{Hom}
\DeclareMathOperator{\End}{End}

\DeclareMathOperator{\diag}{diag}
\DeclareMathOperator{\tr}{tr}
\DeclareMathOperator{\Tr}{Tr}
\DeclareMathOperator{\inv}{inv}

\DeclareMathOperator{\Spec}{Spec}
\DeclareMathOperator{\im}{im}
\DeclareMathOperator{\rank}{rank}

\DeclareMathOperator{\Ad}{Ad}

\DeclareMathOperator{\res}{res}

\DeclareMathOperator{\Span}{span}

\DeclareMathOperator{\Frac}{Frac}

\newcommand{\proofstep}[2]{%
	\par\smallskip\noindent\textit{Step~#1. #2.}\enspace\ignorespaces}
\numberwithin{equation}{section}

\title[Lifting mod $p$ Galois representations]{Lifting mod $p$ Galois representations over global fields}
\author{Yufan Luo}
\address{Shanghai Institute for Mathematics and Interdisciplinary Sciences (SIMIS), Shanghai 200433, China}
\address{Research Institute of Intelligent Complex Systems, Fudan University, Shanghai 200433, China}

\begin{document}
	
	\begin{abstract}
		Let $K$ be a global field with absolute Galois group $G_{K}$ and let $k$ be a finite field. We prove that every continuous representation $G_K\to\GL_n(k)$ admits a lift to characteristic zero which is unramified outside a finite set of primes of $K$.
	\end{abstract}
	
	\maketitle
	\tableofcontents
	
	\section{Introduction}\label{sec:introduction}
	
	Let $K$ be a global field with absolute Galois group $G_K$. Let $k$ be
	a finite field of characteristic $p$ and let $W(k)$ be the ring of
	infinite Witt vectors over $k$. We put $E_0=W(k)[1/p]$. Let
	$\rhobar:G_K\to\GL_n(k)$ be a continuous representation. A \emph{lift
		to characteristic zero} of $\rhobar$ means a finite extension $E/E_0$
	and a continuous representation
	\[
	\rho:G_K\longrightarrow\GL_n(\mathcal O_E),\qquad
	\rho\bmod\mathfrak m_E\simeq\rhobar\otimes_k k_E,
	\]
	where $\mathcal O_E$, $\mathfrak m_E$, and $k_E$ denote the ring of integers,
	maximal ideal, and residue field of $E$. In this paper, we study the
	following question.
	
	\begin{introquestion}\label{ques:char-zero-lift}
		Does every continuous representation $\rhobar:G_K\to\GL_n(k)$ admit a
		lift to characteristic zero?
	\end{introquestion}
	
	Our main theorem resolves Question~\ref{ques:char-zero-lift} in the affirmative.
	
	\begin{theorem}\label{thm:main}
		Let $K$ be a global field and let $k$ be a finite field of
		characteristic $p$. Then, for every $n\geq1$, every continuous
		representation $\rhobar:G_K\to\GL_n(k)$ admits a lift to characteristic
		zero that is unramified outside a finite set of primes of $K$.
	\end{theorem}
	
	\begin{remark}\label{rem:scope}
		\begin{enumerate}
			\item Let $S$ be a finite set of primes of $K$ containing all
			primes at which $\rhobar$ ramifies. Then $\rhobar$ need not
			admit a lift to characteristic zero that is unramified outside
			$S$ (see \cite[Theorem~1.7]{LuoPrescribed}). In
			Theorem~\ref{thm:main} we allow $S$ to be enlarged by finitely
			many auxiliary primes.
			\item The coefficient extension in Theorem~\ref{thm:main}
			is necessary in general. For every odd prime $p$, Scavia
			\cite[Theorem~1.3]{Scavia} constructs a \emph{non-semisimple}
			representation $G_{\Q}\to\GL_{2p(p-1)}(\Fp)$ which admits no
			lift to $\Z/p^2\Z$.
			\item We conjecture that if $\rhobar$ is semisimple, then it
			always admits a lift to $\GL_n(W(k))$. The author will prove
			this conjecture in forthcoming work.
			\item Over a number field, one cannot in general
			require the lift in Theorem~\ref{thm:main} to be \emph{geometric},
			that is, unramified outside finitely many primes and de Rham at
			every prime above $p$. Calegari constructs an even surjection
			$\rhobar:G_{\Q}\twoheadrightarrow\SL_2(\F_{11})$ admitting no
			geometric lift \cite[Theorem~1.4 and Corollary~5.5]{Calegari}.
		\end{enumerate}
	\end{remark}
	
	\subsection{Earlier work}
	Let $F$ be a local field with absolute Galois group $G_F$.
	The author proved in \cite[Theorem~1.1]{LuoLocal} that every
	continuous representation $G_F\to\GL_n(k)$ admits a lift to
	$\GL_n(W(k))$.
	
	For odd $p$, the proof of Serre's modularity conjecture by Khare
	and Wintenberger \cite{KW1,KW2} (see also \cite{Kisin}) implies that
	every continuous, odd, absolutely irreducible representation
	$\rhobar:G_{\Q}\to\GL_2(k)$ admits a lift to characteristic zero.
	
	For $K=\Q$ and $p\ge5$, Ramakrishna \cite[Theorem~1]{Ram}
	constructed finitely ramified lifts to $\GL_2(W(k))$ under
	hypotheses on the image and cohomology of an absolutely irreducible
	residual representation. He further developed the method of
	auxiliary primes in his work on the conjectures of Serre and
	Fontaine--Mazur \cite{Ram02}.
	
	Over an arbitrary number field $K$, Khare and Larsen
	\cite[Proposition~3.7]{KL} proved that every reducible continuous
	representation $G_K\to\GL_2(k)$ lifts to $\GL_2(W(k))$.
	For $p\ge7$, Tomiyama \cite{Tomiyama} proved that a continuous
	representation $\rhobar:G_K\to\GL_2(k)$ admits a finitely ramified
	lift to $\GL_2(W(k))$ if
	$H^2(G_{K_v},\mathfrak{sl}_2(k))=0$ for every $v\mid p$.
	Here $G_{K_v}$ acts on trace-zero matrices by conjugation through
	$\rhobar|_{G_{K_v}}$.
	
	In higher dimensions, Fakhruddin, Khare and Patrikis
	\cite[Theorem~6.21]{FKP21} proved a lifting theorem with finite
	ramification over arbitrary number fields, without an oddness
	assumption. For $\GL_n$, the hypotheses include that $p$ is
	sufficiently large in terms of $n$, that $[K(\mu_p):K]=p-1$,
	and that $\rhobar|_{G_{K(\mu_p)}}$ is absolutely irreducible.
	The theorem also requires local lifts with a prescribed determinant
	and a smoothness condition at the primes above $p$. For lifting
	results allowing ramification at infinitely many primes, see
	Khare, Larsen and Ramakrishna \cite[Main Theorem]{KLR} and
	Fakhruddin, Khare and Patrikis \cite[Theorem~B]{FKP21}.
	
	For a global function field $K$ with $\operatorname{char}K\ne p$,
	B\"ockle and Khare \cite{BK05} constructed finitely ramified lifts
	to $\GL_n(W(k))$ under hypotheses on the residual image and
	ramification. For $p$ sufficiently large in terms of $n$,
	Fakhruddin, Khare and Patrikis \cite[Theorem~E]{FKP22} proved
	a lifting theorem which also applies to certain reducible
	representations.
	
	When $\operatorname{char}K=p$, Theorem~\ref{thm:main} was proved
	independently by B\"ockle \cite[Theorem~1.7]{Boeckle03} and by
	Emerton and Kisin \cite[Theorem~0.2]{EK}.
	In this case one can take the finitely ramified lift to have
	values in $\GL_n(W(k))$.
	
	\subsection{Sketch of the proof}
	From now on we assume that $\operatorname{char}K\ne p$.
	We treat number fields and global function fields together.
	
	For $n=1$ the Teichm\"uller lift suffices. Suppose that $n\ge2$.
	Let $\OO$ be the ring of integers of a finite extension of $E_0$
	and let $\pi$ be a uniformizer. Suppose we have found a lift
	\[
	\rho_m:G_K\longrightarrow\GL_n(\OO/\pi^m)
	\]
	unramified outside a nonempty finite set $S$ of primes of $K$.
	If $K$ is a number field, we include in $S$ all infinite primes
	and all primes above $p$. A lift modulo $\pi^{m+1}$ may require
	new primes of ramification. If we enlarge $S$ at every step, the
	limit may be ramified at infinitely many primes.
	
	We first fix $\OO$ and construct lifts to arbitrarily high finite
	precision, allowing $S$ to grow (Proposition~\ref{prop:seed}).
	We then choose \emph{one} sufficiently precise lift. Keeping this
	lift fixed, we enlarge $S$ a finite number of times. The resulting
	set of primes suffices at every higher precision
	(Proposition~\ref{prop:stop-lift}).
	
	Both arguments use the same observation. To gain one more
	coefficient we allow ourselves to change the last few coefficients
	of $\rho_m$. For example, suppose $m\ge5$.
	To reach precision $m+1$ we may keep only $\rho_m\bmod\pi^{m-2}$.
	We are then free to choose three coefficients. Compare this
	problem with that of keeping $\rho_m$ fixed and lifting to
	precision $m+3$. Both corrections are measured modulo $\pi^3$.
	In these coordinates the first error is $\pi^2$ times the second.
	
	More precisely, fix a character $\delta:G_K\to\OO^\times$
	lifting $\det\rho_m$ and unramified outside $S$. For each $v\in S$
	fix a lift of $\rho_m|_{G_{K_v}}$ to $\GL_n(\OO)$ with determinant
	$\delta|_{G_{K_v}}$. Let $\Omega(i,j)$ denote the obstruction
	class defined in \eqref{eq:obstruction} for lifting
	$\rho_m\bmod\pi^i$ to precision $j$ with these local lifts and
	determinant. For $l\ge2$ and $m\ge2l-1$, Lemma~\ref{lem:window}
	gives
	\begin{equation}\label{eq:intro-obstruction}
		\Omega(m-l+1,m+1)=\pi^{l-1}\Omega(m,m+l).
	\end{equation}
	A single choice of lifts of the matrices gives the same errors
	on both sides. On the left we divide the errors by $\pi^{m-l+1}$ and on the right by $\pi^m$.
	
	Why is this useful? The changes we allow in the local lifts
	determine subgroups of the local cohomology groups. The global
	classes satisfying the orthogonal local conditions form the dual
	Selmer group $B_l$ (Section~\ref{sec:obstruction}). By
	Poitou--Tate duality, we can lift from $m-l+1$ to $m+1$
	with the allowed changes if the obstruction pairs trivially with
	$B_l$. For $\eta\in B_l$, we have
	\[
	\langle\Omega(m-l+1,m+1),\eta\rangle
	=\langle\Omega(m,m+l),\pi^{l-1}\eta\rangle .
	\]
	Thus we need only arrange that $\pi^{l-1}B_l=0$. Since $B_l$ is
	killed by $\pi^l$, the only cyclic summands we have to remove are
	those isomorphic to $\OO/\pi^l$. For example, when $l=3$, summands
	isomorphic to $\OO/\pi$ or $\OO/\pi^2$ contribute nothing to the
	pairing.
	
	We now describe the five steps of the proof.
	
	\proofstep{1}{Choose compatible local lifts}
	At a finite prime of residue characteristic different from $p$,
	we first lift inertia and then Frobenius. This covers every prime
	of a function field. For a number field we also need a smooth
	point of the space of local lifts with prescribed determinant at
	each prime above $p$. Using the theorem of
	B\"ockle, Iyengar and Pa\v{s}k\={u}nas \cite{BIP}, we find a
	solution of the deformation equations over a power series ring
	in one variable in characteristic $p$ with a nonzero Jacobian
	minor. We substitute $\pi=\zeta_{p^r}-1$ for this variable
	modulo $p$. For sufficiently large $r$ the resulting approximation
	lifts to an exact solution by Newton's method. In Sections~\ref{sec:framed} and~\ref{sec:local}
	we choose all the local lifts over a common coefficient ring
	and arrange that the local determinants are the restrictions of
	a single global character.
	
	\proofstep{2}{Prescribe inertia and Frobenius}
	Let $J$ be a finite quotient of $G_K$ through which both the
	representation we want to lift and the prescribed characters
	factor. A dual cocycle that does not factor through $J$ can detect
	two Frobenius elements with the same image in $J$. By choosing
	pairs of new primes with these Frobenius elements and prescribing
	opposite inertia values, we can cancel the corresponding pairings.
	Thus we need only deal with classes inflated from $J$
	(Lemma~\ref{lem:inertia}). The resulting Frobenius matrices at
	the new primes may prevent further lifting. When the error is a
	product of commutators in a suitable subgroup, we can move the
	ramification to other primes and prescribe Frobenius there as well
	(Lemma~\ref{lem:move}).
	
	\proofstep{3}{Construct a lift with large congruence image}
	Given $h\ge3$, choose $\OO$ so that $v_\pi(p)>h$. After extending
	$k$ we have $\OO/\pi^h\simeq k[t]/(t^h)$ via $t\mapsto\pi$.
	We prescribe two kinds of inertia matrices. The matrices $I+tN$
	with $N^2=0$ supply all traceless directions in degree one.
	The diagonal matrices $I+tE_{ii}$ allow us to obtain the higher
	congruence subgroups by taking commutators, even when $p\mid n$
	(Lemma~\ref{lem:graded}). For this we choose the determinant
	character along with the representation.
	
	How can we make the obstruction vanish on the classes inflated
	from $J$ while retaining these inertia matrices? We start with many
	sets of variables, each giving all the required inertia matrices.
	Keeping or discarding each set gives a system of polynomial
	equations in variables taking the values zero and one. Both the
	number of equations and their degrees are bounded independently
	of the number of sets. The zero solution therefore cannot be
	the only one when there are sufficiently many sets
	(Proposition~\ref{prop:many-variables}).
	
	\proofstep{4}{Lift to arbitrary precision over a fixed ring}
	The diagonal primes in Step~3 serve a second purpose. We can
	vary Frobenius at these primes while keeping inertia fixed.
	Proposition~\ref{prop:diagonal} gives a power $w$ of $p$, depending
	only on $n,p,k$, such that $\pi^{w-1}$ kills every class inflated
	from the finite image and orthogonal to these variations. We choose
	$w$ first, then take $h=3w$ in Step~3. By
	\eqref{eq:intro-obstruction} with $l=w$, we can vary Frobenius
	so that the obstruction annihilates all the inflated classes.
	Step~2 now applies at every higher precision
	(Lemma~\ref{lem:mixed-step}).
	
	At this stage we could already take a limit if we allowed
	infinitely many primes of ramification. For the last step we
	need a bound on the depth at which local corrections are possible.
	Section~\ref{sec:uniform} gives a bound independent of both the
	precision and the new primes.
	
	\proofstep{5}{Fix the set of primes}
	Choose a second length $W$, now allowed to depend on $\OO$,
	and one sufficiently precise lift $P_N$ from Step~4.
	If the dual Selmer group has a summand of length $W$, a comparison
	at lengths $W$ and $W-1$ gives a summand of length $W$ in the
	Selmer group as well. Over a function field the two groups have
	the same number of summands of length $W$. We choose a prime
	at which we can detect
	both summands. Allowing one direction of ramification at this
	prime removes dual classes. Imposing one equation on Frobenius
	may introduce new dual classes, but the Selmer class bounds the
	gain. The loss is strictly larger (Lemma~\ref{lem:stop-drop}).
	
	The length of the dual Selmer group can decrease only finitely
	many times. We arrive at a fixed set $S$ with $\pi^{W-1}B_W=0$.
	We now apply \eqref{eq:intro-obstruction} with $l=W$ at every
	higher precision, keeping the same set $S$ and the same dual
	Selmer group. The congruences
	\[
	P_{m+1}\equiv P_m\pmod{\pi^{m-W+1}}\qquad(m\ge N)
	\]
	show that every fixed reduction eventually stabilizes. The
	compatible stable reductions give the desired lift.
	
	\subsection{Notation}
	When we extend residue fields, $k_0$ denotes the original field and $k$ a finite
	extension chosen during the construction. A lift of a $k_0$-basis of $k$
	is a $W(k_0)$-basis of $W(k)$, by successive approximation and reduction
	of a primitive relation modulo $p$. In particular, all the coefficient
	extensions used below are finite over $W(k_0)[1/p]$.
	
	For a prime $v$ of $K$ write $K_v$ for the completion and
	$G_v=G_{K_v}$. A choice of a prime above $v$ identifies $G_v$
	with a decomposition subgroup of $G_K$. For a finite prime $v$
	write $\ell_v$ for the residue characteristic and $\mathrm Nv$
	for the cardinality of the residue field. For a nonempty finite
	set $S$ of primes let $G_{K,S}$ denote the Galois group over $K$
	of the maximal separable extension of $K$ unramified at all
	finite primes outside $S$.
	
	If $K$ is a function field, let $\F_{q_0}$ be the full field of
	constants of $K$. Every prime $v$ is a closed point of the smooth
	projective curve $C$ over $\F_{q_0}$ with function field $K$.
	In particular, $v$ is finite, $\ell_v=\operatorname{char}K\ne p$
	and $\mathrm Nv=q_0^{\deg v}$, where the degree is taken over
	$\F_{q_0}$. Since $S$ is nonempty, $C\setminus S$ is affine
	and equals $\Spec\OO_{K,S}$.
	
	All finite Galois modules are discrete with continuous action.
	All cohomology is continuous. For a finite $\Fp[G_K]$-module
	$V$ put $V^D=\Hom_{\Fp}(V,\Fp)(1)$. The action of $G_K$ on
	$\mathfrak{sl}_n(k)$ is given by
	$g\cdot X=\rhobar(g)X\rhobar(g)^{-1}$. We write $\tr$ for the
	matrix trace and $\Tr$ for the field trace.
	
	We use $\rhobar$ also for the scalar extension of the given representation.
	Unless otherwise specified, $\OO$ is the ring of integers of a finite
	extension of $W(k)[1/p]$, $\pi$ is a uniformizer, and $v_\pi(\pi)=1$.
	We fix two compatible systems of primitive $p^r$th roots of
	unity, $\zeta_{p^r}\in\overline{\Q}_p$ for the coefficient rings
	and $\xi_{p^r}\in K^{\mathrm{sep}}$ for Galois cohomology.
	A representation $P$ of \emph{height $m$} takes values in
	$\GL_n(\OO/\pi^m)$. Keeping the first $i$ coefficients of $P$
	means fixing $P\bmod\pi^i$. We write $\ell$ for length over $\OO$.
	For homomorphisms $\rho_1,\ldots,\rho_a$ with common domain $G$,
	we write $\ker(\rho_1,\ldots,\rho_a)$ for the intersection of
	the kernels. The \emph{joint image} is the image of
	$g\mapsto(\rho_1(g),\ldots,\rho_a(g))$.
	A congruence of \emph{depth $a$} is a congruence modulo $\pi^a$.
	We call a specified local lift a \emph{local target}. At a prime
	already in $S$ we try to retain this lift when enlarging $S$.
	
	\subsection{Formal verification in Lean}\label{sec:lean}
	In the equal-characteristic case $\operatorname{char}K=p$,
	we invoke the lifting theorem proved independently by
	B\"ockle \cite[Theorem~1.7]{Boeckle03} and by Emerton and
	Kisin \cite[Theorem~0.2]{EK}.
	For $\operatorname{char}K\ne p$, the proof of
	Theorem~\ref{thm:main} has been fully formalized in Lean~4,
	without any additional hypotheses. The formalization is
	\texttt{sorry}-free and depends only on the three standard
	Lean axioms \texttt{Classical.choice}, \texttt{propext}
	and \texttt{Quot.sound}.

	The code, a concordance with the paper and verification instructions are available at\\
	\url{https://yufanluo-math.github.io/files/global-field-lifting/}.

	\section{Duality and lifting with local conditions}\label{sec:preliminaries}
	
	Let $V$ be a finite $p$-primary $G_K$-module. Let $S$ be a
	nonempty finite set of primes of $K$. We say that $S$ is
	\emph{admissible} for $V$ in the following cases.
	\begin{enumerate}
		\item For a number field $K$, we require $S$ to contain all infinite
		primes, all primes above $p$ and all primes where $V$ is ramified.
		\item For a function field $K$, we require only that $S$ contain all primes
		where $V$ is ramified.
	\end{enumerate}
	We use the same convention for a representation. For several
	modules or representations we require $S$ to be admissible for
	each one.
	
	Suppose $S$ is admissible for $V$. Then $G_K$ acts on $V$
	through $G_{K,S}$ and $\#V$ is a unit in $\OO_{K,S}$. Indeed,
	$\ell_v\ne p$ at every finite prime $v\notin S$.
	We write $H^i_S(V)=H^i(G_{K,S},V)$.
	In the number field case we use Tate cohomology at the infinite
	primes in the duality sequences. In formulas for orders, $H^0$
	always denotes ordinary invariants.
	
	\subsection{Pairings}
	The pairing $(X,A)\mapsto\Tr_{k/\Fp}\tr(XA)$ on
	$\mathfrak{gl}_n(k)$ is perfect. The annihilator of
	$\mathfrak{sl}_n(k)$ is the line $kI$. Indeed, the off-diagonal
	matrix units and the diagonal differences, together with all
	their $k$-multiples, test the off-diagonal entries and the
	differences of diagonal entries of $A$. Thus
	\[
	\mathfrak{sl}_n(k)^D\simeq
	\bigl(\mathfrak{gl}_n(k)/kI\bigr)(1),
	\]
	even when $p\mid n$. We denote the $p$-adic cyclotomic character
	by $\epsilon_p$ and the reduction modulo $p$ by $\bar\epsilon_p$.
	
	Let $V$ be a finite $G_K$-module killed by $p^a$, and put
	$V^D=\Hom(V,\mu_{p^a})$. Suppose $S$ is admissible for $V$. Then $S$
	is also admissible for the Cartier dual $V^D$. Indeed, every
	$v\notin S$ is finite with $\ell_v\ne p$, so inertia at $v$
	acts trivially on $\mu_{p^a}$. For local classes
	$x_v\in H^1(K_v,V)$ and $y_v\in H^1(K_v,V^D)$ put
	\[
	(x,y)_S=\sum_{v\in S}\inv_v(x_v\cup y_v).
	\]
	At every $v\notin S$ the unramified subgroups are exact
	annihilators under local Tate duality. By the Poitou--Tate
	sequence the images of
	\[
	H^1_S(V)\longrightarrow\prod_{v\in S}H^1(K_v,V),
	\qquad
	H^1_S(V^D)\longrightarrow\prod_{v\in S}H^1(K_v,V^D)
	\]
	are exact annihilators under $(\ ,\ )_S$
	\cite[I, Theorems~2.6 and~4.10]{Milne}.
	
	Use the primitive $p$th root of unity $\xi_p\in K^{\mathrm{sep}}$
	to identify the underlying group of $\mu_p$ with $\Fp$.
	Normalize the invariant on $p$-torsion by $1/p\mapsto1$.
	At a finite prime $v$ with $\ell_v\ne p$ we choose
	a prime above $v$, an arithmetic Frobenius lift $\phi$, and a generator
	$\tau$ of the pro-$p$ part of tame inertia carrying $\varpi_v^{1/p}$
	to $\xi_p\varpi_v^{1/p}$ for a uniformizer $\varpi_v$. When evaluating
	a cochain we choose a lift of $\tau$ to inertia. Let $u_v$ be the
	unramified $\Fp$-valued character with $u_v(\phi)=1$. For
	$V$ killed by $p$, $C\in V^{G_{K_v}}$ and $\eta\in Z^1(K_v,V^D)$ we have
	\begin{equation}\label{eq:fixed-frobenius-pairing}
		\inv_v((u_v C)\cup\eta)=\langle C,\eta(\tau)\rangle.
	\end{equation}
	To see this, evaluate $\eta$ at $C$ to get a Kummer class.
	We recall the sign convention for this calculation, which we
	will also use with $m$ a higher power of $p$. Let $u$ be the
	unramified character with $u(\phi)=1\in\Z/m\Z$, and let
	$\kappa(a)$ be the Kummer class of $a\in K_v^\times$. Then
	\[
	\inv_v(u\cup\kappa(a))=v(a)/m\quad\text{in }\Q/\Z .
	\]
	Indeed, choose integer representatives $U$ for the values of $u$
	on the cyclic quotient cut out by $u$ and put $b^m=a$. The coboundary of $g\mapsto b^{U(g)}$
	is $(\kappa(a)\cup u)a^{dU/m}$. Graded commutativity therefore
	represents $u\cup\kappa(a)$ by $a^{dU/m}$ in the Brauer group.
	The invariant of this class is $v(a)/m$ by the definition using arithmetic
	Frobenius \cite[Part~II, \S4, (4.1), (4.5)--(4.6)]{NeukirchCFT}.
	Since $\tau$ acts on $a^{1/p}$ through $\xi_p^{v(a)}$,
	this proves \eqref{eq:fixed-frobenius-pairing}, also for ramified $V$.
	
	\subsection{Local lifts and Frobenius}
	An \emph{integral local lift} at $v$ is a continuous lift of
	$\rhobar|_{G_{K_v}}$ to the chosen coefficient ring, with the
	prescribed determinant. To compare a finite-level representation
	with such a lift, we allow conjugation by a matrix congruent to
	$I$ modulo the uniformizer. When the residual action is trivial,
	first-order coboundaries vanish.
	
	\begin{lemma}\label{lem:cyclotomic-open}
		Let $H$ be an open subgroup of $G_K$. Then
		$\epsilon_p(H)$ is open in $\Zp^\times$. In particular,
		$1+p^a\in\epsilon_p(H)$ for all sufficiently large integers $a$.
	\end{lemma}
	
	\begin{proof}
		Let $L$ be the fixed field of $H$. If $K$ is a number field,
		put $F=\Q(\mu_{p^\infty})$. Then $\epsilon_p(H)$ identifies
		with $\Gal(F/(L\cap F))$, which is open in $\Zp^\times$ since
		$L\cap F$ is finite over $\Q$.
		
		Suppose that $K$ is a function field and that $\F_{q_0^f}$ is
		the full field of constants of $L$. All roots of unity of
		$p$-power order are constants. Hence
		$\epsilon_p(H)=\overline{\langle q_0^f\rangle}$.
		Choose a positive power $u$ of $q_0^f$ in $1+p\Zp$ for odd $p$
		and in $1+4\Z_2$ for $p=2$. Since $u$ is an integer greater
		than one, $\log u\ne0$. Thus $\Zp\log u$ is open in $\Zp$,
		which proves the assertion.
	\end{proof}
	
	We always prescribe Frobenius in the joint image, since the
	fields cut out by the individual coordinates may intersect.
	Let $M/K$ be the finite Galois extension cut out by this image
	and let $g\in\Gal(M/K)$. We can choose a prime $q$ outside any
	given finite set and a prime above $q$ with arithmetic Frobenius
	$g$. For number fields this is the Chebotarev density theorem
	\cite[Chap.~VII, Theorem~13.4]{Neukirch}.
	
	For function fields one must take account of the constants.
	If the full field of constants of $M$ is $\F_{q_0^d}$ and $g$
	acts on $\F_{q_0^d}$ by $x\mapsto x^{q_0^a}$, then we can take
	$q$ of any sufficiently large degree congruent to $a$ modulo $d$
	\cite[Theorem~1.4]{Fried}. In both cases a choice of the prime
	above $q$ realizes the specified element of the conjugacy class.
	When the joint image includes $\epsilon_p\bmod p^b$, the
	cyclotomic coordinate of $g$ gives $\mathrm Nq\bmod p^b$.
	
	\subsection{The obstruction class}\label{sec:obstruction}
	Let $S$ be admissible for the finite $p$-primary $G_K$-module $V$.
	We may also write $V^D=\Hom(V,(\Qp/\Zp)(1))$. If $V$ is an
	$\OO$-module, scalars act on $V^D$ by precomposition. We use the
	complex of continuous cochains with compact support, namely the
	mapping cone of restriction to the local cochains, shifted by $-1$.
	For a number field we take complete Tate cochains at the infinite
	primes. In particular, the complex at a complex prime may be taken
	to be zero.
	The pairing
	\begin{equation}\label{eq:pair}
		H^2_c(G_{K,S},V)\times H^1_S(V^D)\longrightarrow\Qp/\Zp
	\end{equation}
	is perfect. The map from the direct sum of the local $H^1$ groups to
	$H^2_c$ is transpose to localization up to the choice of sign.
	These assertions follow from
	\cite[Definition~4.2.1 and Theorem~4.2.6]{LimPT}, applied with
	coefficient ring $\Zp$ to a finite module in degree zero. We record
	the signs in the cone in order to describe the local term explicitly.
	
	Consider an exact sequence of finite groups
	$1\to V\to\widetilde J\to J\to1$ with abelian $p$-primary kernel.
	Let $P:G_{K,S}\to J$ be a continuous homomorphism. For each
	$v\in S$ fix a continuous lift $\sigma_v:G_v\to\widetilde J$
	of $P|_{G_v}$. The action on $V$ is the conjugation action of
	$J$ pulled back by $P$. In a matrix lifting problem with fixed
	determinant we take the pullback that records this determinant.
	Choose a normalized continuous section $s$ over
	the given representation, as a map of sets. In additive notation for
	the kernel, define
	\[
	c(g,h)=s(g)s(h)s(gh)^{-1},\qquad b_v(g)=\sigma_v(g)s(g)^{-1}.
	\]
	Associativity and the local homomorphism property give
	$dc=0$ and $db_v=-\res_v c$. With the differential
	\[
	(f,(t_v)_v)\longmapsto (df,(-\res_v f-dt_v)_v)
	\]
	on the cone, the pair is a cocycle. We call
	\begin{equation}\label{eq:obstruction}
		\Omega(P,(\sigma_v)_{v\in S})=[c,(b_v)_{v\in S}]
		\in H^2_c(G_{K,S},V)
	\end{equation}
	the \emph{obstruction class} for lifting $P$ with the prescribed
	local lifts. We abbreviate the class to $\Omega$ when the data
	are understood. The class $\Omega$ is independent of the choice
	of $s$. Indeed, replacing $s$ by $g\mapsto f(g)s(g)$ replaces
	$c$ by $c+df$ and $b_v$ by $b_v-\res_v f$. At a real prime with complex conjugation
	$\iota$, one reads normalized cochains in degrees one and two at
	$\iota$ and $(\iota,\iota)$, respectively. The two relevant
	differentials are $\iota-1$ and $1+\iota$.
	
	Suppose the allowable changes of the local lifts give subgroups
	$L_v\subset H^1(K_v,V)$. The corresponding dual Selmer group is
	\[
	B=\{\eta\in H^1_S(V^D):\res_v\eta\in L_v^\perp\text{ for every }v\in S\}.
	\]
	If $\Omega$ annihilates $B$, duality shows that $\Omega$ lies in the image of
	$\bigoplus_v L_v$ under the local boundary. More explicitly, for
	suitable local representatives $z_v$ of classes in $L_v$ one has
	\begin{equation}\label{eq:correction}
		c=df,\qquad b_v=z_v-\res_v f-dt_v.
	\end{equation}
	The section $g\mapsto(-f(g))s(g)$ is now a homomorphism.
	The remaining local errors are $z_v-dt_v$. If the allowed changes
	include coboundaries, we can change the local lifts by
	$-z_v+dt_v$ to obtain exact agreement. For local lifts prescribed
	up to conjugacy, conjugation by elements of $V$ absorbs the
	coboundaries.
	
	\subsection{Allowing earlier coefficients to change}
	The two problems in \eqref{eq:intro-obstruction} have the same
	coefficient module. The difference lies in the precision that we
	insist on preserving. Write $O_l$ for the obstruction when we
	keep all $m$ coefficients and $\Omega_l$ for the obstruction when
	we keep only the first $m-l+1$.
	
	\begin{lemma}\label{lem:window}
		Let $S$ be a nonempty finite set of primes of $K$. If $K$ is
		a number field, assume that $S$ contains all infinite primes
		and all primes above $p$. Let $l\ge2$, $m\ge2l-1$, and put
		$a=m-l+1$. Let
		\[
		P_m:G_{K,S}\to\GL_n(\OO/\pi^m),\qquad
		\delta:G_{K,S}\to\OO^\times
		\]
		be continuous homomorphisms with $\det P_m=\delta\bmod\pi^m$. For every $v\in S$
		fix a continuous lift $\sigma_v:G_v\to\GL_n(\OO)$ of $P_m|_{G_v}$
		with determinant $\delta|_{G_v}$. Put $T_l=\mathfrak{sl}_n(\OO/\pi^l)$
		with the conjugation action of $P_m\bmod\pi^l$ and $D_l=T_l^D$.
		
		With determinant $\delta$ and local lifts $(\sigma_v)_{v\in S}$
		at the indicated precisions, let $O_l$ be the obstruction class
		for lifting $P_m$ modulo $\pi^{m+l}$, and let $\Omega_l$ be the one
		for lifting $P_m\bmod\pi^a$ modulo $\pi^{m+1}$. Then
		\begin{equation}\label{eq:window}
			\Omega_l=\pi^{l-1}O_l\qquad\text{in }H^2_c(G_{K,S},T_l).
		\end{equation}
		In particular $\Omega_l$ pairs trivially with every element of
		$H^1_S(D_l)$ killed by $\pi^{l-1}$.
	\end{lemma}
	
	\begin{proof}
		Put $a=m-l+1$. For $i=m$ and $i=a$ the kernel of the
		fixed-determinant lifting problem from height $i$ to height
		$i+l$ identifies with $T_l$ by
		\[
		I+\pi^i X\longmapsto X\bmod\pi^l .
		\]
		Indeed $i\ge l$, so multiplication is additive in the kernel,
		the determinant condition is $\tr X=0$, and conjugation factors
		through $P_m\bmod\pi^l$.
		
		Choose one normalized section $s$ to height $m+l$ by lifting
		the finitely many joint values of $P_m$ and $\delta\bmod\pi^{m+l}$
		and rescaling one row to correct the determinant. The errors
		$s(g)s(h)s(gh)^{-1}$ and $\sigma_v(g)s(g)^{-1}$ have the form
		$I+\pi^m c(g,h)$ and $I+\pi^m b_v(g)$. Reduce the same section
		to height $m+1=a+l$. For either error we have
		\[
		I+\pi^m X=I+\pi^a\bigl(\pi^{l-1}X\bigr).
		\]
		Thus the cocycle for $\Omega_l$ is $\pi^{l-1}$ times the cocycle
		for $O_l$, including the local terms. This proves \eqref{eq:window}.
		The last assertion follows by moving $\pi^{l-1}$ to the second
		argument of \eqref{eq:pair}.
	\end{proof}
	
	Using a single section gives more than divisibility of the error
	matrices. We know that the quotient $(c,(b_v)_v)$ is a
	cocycle. This is why the divisibility holds in cohomology.
	
	\section{Local lifts at primes above \texorpdfstring{$p$}{p}}\label{sec:framed}
	
	This section is needed only when $K$ is a number field.
	We need local lifts over fields of a particular form. The reason is that
	later we shall prescribe diagonal inertia using roots of unity. The next
	theorem allows us to use the same cyclotomic field for both purposes.
	
	We keep a basis throughout, so that two
	lifts with different matrices are distinct even if they are conjugate.
	This is the meaning of \emph{framed}.
	
	\begin{theorem}\label{thm:transverse}
		Let $n\ge1$, let $F/\Qp$ be finite and let
		$\rhobar_F:G_F\to\GL_n(k)$ be a continuous representation.
		Put $\psi=[\det\rhobar_F]$, the Teichm\"uller lift of
		$\det\rhobar_F$, and $d=(1+[F:\Qp])(n^2-1)$.
		Then there exist a finite extension $l/k$ and an integer
		$r_0\ge1$ such that, for every $r\ge r_0$, there is a
		continuous lift
		\[
		\rho_F:G_F\longrightarrow\GL_n(W(l)[\zeta_{p^r}]),\qquad
		\det\rho_F=\psi .
		\]
		The corresponding point of the generic fibre of the framed deformation
		ring with determinant $\psi$ is smooth of dimension $d$. In a
		neighbourhood of this point one can take as analytic coordinates
		$d$ matrix entries of the images of finitely many elements of $G_F$.
	\end{theorem}
	
	\begin{proof}
		We first solve the deformation equations over a power series
		ring in one variable in characteristic $p$, keeping a Jacobian
		minor nonzero. Substitution of a cyclotomic uniformizer for
		the variable then gives an approximation to which Newton's
		method applies.
		
		\proofstep{1}{Write the equations for framed lifts}
		Put $G=G_F$, $W=W(k)$ and $H=\ker\rhobar_F$. Write
		$H^{(p)}$ for the maximal pro-$p$ quotient of $H$.
		All lifts to finite local coefficient rings factor through
		$G'=G/\ker(H\to H^{(p)})$, since the kernel of reduction of matrices
		is a $p$-group. This quotient is topologically finitely generated.
		Indeed, $H^1(H,\Fp)$ is finite by Kummer theory after adjoining $\mu_p$
		to the fixed field of $H$. Restriction is injective since the degree
		is prime to $p$, and the multiplicative group of a local field
		of characteristic different from $p$ modulo $p$th powers is
		finite. At a finite prime $v$ with $\ell_v\ne p$, finiteness
		follows from the fact that raising to the $p$th power is an
		automorphism of the group of principal units.
		
		Choose generators of $G'$ and lift their residual matrices to $W$.
		Add an independent variable to each entry. The group relations and
		the determinant equations cut out the framed ring $R=W[[X_1,\ldots,X_m]]/J$.
		Indeed, on each Artin quotient these equations say exactly that the
		matrices define a continuous lift with determinant $\psi$.
		
		Choose a finite extension $L/W[1/p]$ containing the images of all
		embeddings of $F$ and with residue field $k_L$ over which all
		constituents of $\rhobar_F$ are absolutely irreducible. Since $\OO_L/W$
		is finite free, $R\otimes_W\OO_L$ is the corresponding framed ring
		over $\OO_L$ with determinant fixed on all of $G$. By
		\cite[\S1.4, Corollary~5.4(1) and Theorem~5.6]{BIP} this ring
		is a flat
		complete intersection of relative dimension $d$ with integral special
		fibre. Thus $A=R/pR$ is a domain of dimension $d$, since extending
		scalars from $k$ to $k_L$ gives that special fibre. The presentation
		over $\OO_L$ has kernel generated by $c=m-d$ elements by
		\cite[Theorem~21.2(ii)]{Matsumura}. The minimal number of generators
		of $J$ is unchanged by this extension, as one sees by reducing $J$
		modulo the maximal ideal of the power series ring. Hence
		\begin{equation}\label{eq:integral-presentation}
			R=W[[X_1,\ldots,X_m]]/(F_1,\ldots,F_c).
		\end{equation}
		
		\proofstep{2}{Choose a one-parameter solution modulo $p$}
		We first find a solution of \eqref{eq:integral-presentation}
		modulo $p$ at which a maximal Jacobian minor is nonzero as a
		power series. The local ring at the generic point of $A$ is
		a field. Nagata's
		Jacobian criterion \cite[Theorem~30.10]{Matsumura} applied to the
		height-$c$ prime $(\bar F_1,\ldots,\bar F_c)$ in $k[[X_1,\ldots,X_m]]$
		gives a Jacobian minor $\Delta$ of size $c$ whose image $a$ in $A$
		is nonzero. Only the variable derivatives occur since $k$ is perfect.
		For $c=0$ take $\Delta=1$.
		
		We seek a local map $A\to l[[t]]$ that does not kill $a$.
		For $a$ a unit the residue map suffices. Otherwise extend $a$
		to a system of parameters $a,x_2,\ldots,x_d$ of the complete local
		domain $A$. By \cite[proof of Theorem~29.4(iii)]{Matsumura}, $A$ is
		finite over the power series subring $k[[a,x_2,\ldots,x_d]]$.
		Quotient by a prime lying over $(x_2,\ldots,x_d)$. The resulting
		domain embeds into the ring of integers of a finite extension of
		$k((a))$. This ring is $l[[t]]$ for a finite extension $l/k$.
		The map is local by integrality, and $a$ remains nonzero.
		
		\proofstep{3}{Lift the solution to characteristic zero}
		Let $b$ be the order of the resulting series for $a$.
		Put $\pi=\zeta_{p^r}-1$ and $\OO=W(l)[\zeta_{p^r}]$. The cyclotomic
		Eisenstein polynomial identifies $\OO/p$ with $l[t]/(t^e)$ by
		$t\mapsto\pi$, where $e=p^{r-1}(p-1)$. Choose $e>2b$.
		Lift the images of the variables to $\pi\OO$. All equation errors
		lie in $\pi^e\OO$ and the minor has valuation $b$.
		
		Keep the $d$ variables outside the minor fixed and apply Newton's
		method to the others. If the errors lie in $\pi^u\OO$ with $u>2b$,
		the inverse Jacobian gives a correction in $\pi^{u-b}\OO$.
		This preserves the valuation of the minor and puts the errors in
		$\pi^{2(u-b)}\OO$. Iteration converges to an exact solution.
		The map consisting of the equations and the $d$ fixed variables
		has invertible derivative there. The analytic inverse function theorem
		\cite[Part~II, Chap.~III, \S9]{SerreLie} gives the asserted coordinates,
		also after any finite extension of the coefficient field.
	\end{proof}
	
	\section{Local lifts and the choice of determinant}\label{sec:local}
	
	From now on we assume $n\ge2$.
	The local lifts must have determinants coming from a single global
	character. We also need to increase the ramification index later
	without changing the chosen lifts.
	
	\begin{proposition}\label{prop:local-coefficients}
		Let $\rhobar:G_K\to\GL_n(k)$ be continuous and let $S$ be a finite
		admissible set for $\rhobar$. Then there exist a finite extension
		$k'/k$, a continuous character $\chi:G_K\to\{\pm1\}$ and an
		integer $r_0\ge1$ with the following properties. Put
		\[
		S_0=S\cup\operatorname{Ram}(\chi),\qquad
		\delta=[\det\rhobar]\chi,\qquad
		\OO_r=W(k')[\zeta_{p^r}].
		\]
		For each $r\ge r_0$ and each $v\in S_0$ there is a continuous
		representation $\sigma_v:G_v\to\GL_n(\OO_r)$ lifting
		$\rhobar|_{G_v}\otimes_k k'$ and satisfying $\det\sigma_v=\delta|_{G_v}$.
		
		If $p$ is odd, then we may take $\chi=1$. The field $k'$ may
		be chosen to contain any given finite extension of $k$.
		
		If $K$ is a number field, then at every $v\mid p$ the lift
		$\sigma_v$ can be chosen to give a smooth point of dimension
		$(1+[K_v:\Qp])(n^2-1)$ in the generic fibre of the framed
		deformation ring with determinant $\delta|_{G_v}$. In this case,
		when $p=2$, we may choose $\chi$ trivial at every $v\mid 2$.
	\end{proposition}
	
	\begin{proof}
		As we enlarge the residue field, we continue to denote the
		enlarged field by $k$. We first construct local lifts of determinant
		$[\det\rhobar]$ up to a possible quadratic factor when $p=2$.
		We then choose a global character realizing all the local
		determinants.
		
		\proofstep{1}{Choose the lifts above $p$ in the number field case}
		For a function field we start with Step~2. For a number field,
		at each $v\mid p$ use Theorem~\ref{thm:transverse} with
		$F=K_v$ and the restriction of $[\det\rhobar]$. Take a common
		extension of the finitely many residue fields. The nonzero
		Jacobian minors remain nonzero under further extensions.
		
		\proofstep{2}{Lift the tame action}
		Let $v\in S$ be a finite prime with $\ell_v\ne p$, and put
		$F=K_v$ and $Q=\mathrm Nv$. First suppose that inertia acts
		through the pro-$p$ quotient of tame inertia. A generator
		acts on the residual space by a unipotent matrix.
		Lift the Jordan matrix by taking multiplication by $1+t$ on
		\[
		\bigoplus_j (W(k)[t]/t^j)^{m_j},
		\]
		and denote the resulting matrix by $U$. Taking constant terms on the
		equal-length blocks gives a split algebra map
		\[
		q:\End_{W(k)[t]}\Bigl(\bigoplus_j(W(k)[t]/t^j)^{m_j}\Bigr)
		\longrightarrow\prod_j M_{m_j}(W(k)).
		\]
		Every endomorphism lifts modulo $p$, since a map from a block
		of length $j$ to one of length $l$ is given by the image of $1$,
		an arbitrary multiple of $t^{\max(0,l-j)}$. On each graded piece
		of the $t$-adic filtration in degree $a$ the matrix of a centralizer unit $C$
		is block triangular with diagonal blocks $q_j(C)$ for $j>a$.
		Hence $\det C=\prod_j\det(q_j(C))^j$. Lift each diagonal block
		with Teichm\"uller determinant by rescaling a row and lift the
		remaining entries arbitrarily. This lifts $C$ with Teichm\"uller
		determinant.
		
		We now construct Frobenius. On a block of length $j$ the
		substitution $S_j f(t)=f((1+t)^Q-1)$ conjugates $U$ to $U^Q$.
		To normalize $\det S_j$ choose $u\equiv1$ modulo the maximal
		ideal with $u^2=Q/[\bar Q]$ and put
		\[
		A_{0,j}=u^{1-j}S_j,\qquad
		\det A_{0,j}=[\bar Q]^{j(j-1)/2}.
		\]
		Indeed, the diagonal entries of $S_j$ are $1,Q,\ldots,Q^{j-1}$.
		For odd $p$ use Hensel's lemma. For $p=2$ we have $[\bar Q]=1$
		and may take $u\in W(k)[\sqrt{-1}]$ after a finite extension
		of $k$, since $1,-1,5,-5$ represent the odd square classes
		in $\Q_2$ and $\sqrt5$ lies in the unramified quadratic extension.
		
		The discrepancy between residual Frobenius and the reduction of this
		operator centralizes $\bar U^Q$. The substitution has invertible
		linear coefficient, so $U^Q$ and $U$ have the same centralizer,
		also after reduction. Lift the discrepancy by the preceding calculation
		and multiply on the left. This gives the required Frobenius.
		Continuity follows from
		$U^z=\sum_a\binom za(U-1)^a$ for $z\in\Z_p$ and from continuous
		powers of Frobenius in the profinite matrix group.
		
		\proofstep{3}{Reduce general inertia to Step~2}
		Let $P=\ker(I_F\to\Z_p(1))$. Wild inertia is a pro-$\ell_v$ group,
		and the quotient of $P$ by wild inertia is
		$\prod_{\ell'\ne p,\ell_v}\Z_{\ell'}(1)$. Since $\ell_v\ne p$,
		every finite quotient of $P$ has order prime to $p$.
		After enlarging $k$ we may assume
		that every irreducible constituent $\tau$ of
		$\rhobar|_P$ is absolutely irreducible. Write $G_\tau$ for the
		stabilizer of the isomorphism class of $\tau$ in $G_F$.
		The group $G_\tau/P$ is an open subgroup of the tame quotient
		considered in Step~2. The inertia subgroup of $G_\tau/P$ is open
		in $\Z_p(1)$, and a Frobenius generator acts by $Q^f$, where
		$f=[G_F:G_\tau I_F]$.
		
		We claim that $\tau$ extends to a representation $\tau_0$ of
		$G_\tau$ over $W(k)$ whose determinant has order prime to $p$.
		Put $\Gamma=\tau(P)$ and $d_\tau=\dim\tau$. Averaging an
		endomorphism of trace one over $\Gamma$ gives a scalar of trace
		one, so $p\nmid d_\tau$. Averaging also gives
		$H^i(\Gamma,\End_k(\tau))=0$ for $i=1,2$. Successive lifting
		modulo powers of $p$ therefore gives a lift $T$ of $\tau$ over
		$W(k)$ factoring through $\Gamma$, unique up to strict conjugacy.
		The commutant of $T$ consists of scalars, by reduction modulo
		$p$ and successive division by $p$.
		
		Consider the group of pairs $(g,C)$ with $g\in G_\tau$ and
		$C\in\GL_{d_\tau}(W(k))$ satisfying
		\[
		CT(x)C^{-1}=T(gxg^{-1})\quad(x\in P),\qquad
		\det C\in[k^\times].
		\]
		The projection onto $G_\tau$ is surjective. Indeed, $g$
		preserves $\ker\tau$, and uniqueness of the lift gives an
		intertwiner after lifting a residual intertwiner. Multiplication
		by a scalar normalizes the determinant, since raising to
		$d_\tau$ is an automorphism of the principal units.
		The kernel consists of the Teichm\"uller scalars for the same
		reason. The graph $\{(x,T(x)):x\in P\}$ is normal, and the
		quotient by this graph is a central extension of $G_\tau/P$
		by $[k^\times]$.
		
		This central extension splits. Indeed, the inertia subgroup
		of $G_\tau/P$ is pro-$p$, whereas $|k^\times|$ is prime to $p$.
		Inflation therefore gives
		\[
		H^2(G_\tau/P,[k^\times])\simeq
		H^2(\widehat\Z,[k^\times])=0 .
		\]
		In the inverse image of a splitting there is exactly one pair
		$(g,C)$ above each $g\in G_\tau$. Projection to the first
		factor is a continuous bijection of profinite groups, hence
		an isomorphism. This gives the required extension $\tau_0$.
		The $\tau$-isotypic summand of the residual space is
		$\bar\tau_0\otimes_k\Hom_P(\tau,k^n)$ as a $G_\tau$-module,
		where $G_\tau$ acts on the source of each homomorphism by
		$\bar\tau_0$ and on the target by $\rhobar$.
		The multiplicity space has trivial $P$-action, so Step~2
		applies. Tensor the resulting lift with $\tau_0$ and induce
		to $G_F$. Summing over the orbits of $\tau$ recovers the residual
		representation. Tensor products and transfer preserve prime-to-$p$
		determinants. Induction introduces only the additional sign of a
		permutation raised to the dimension of the inducing representation.
		Thus for odd $p$ we have Teichm\"uller determinant, and for $p=2$
		there can also be a quadratic factor.
		
		\proofstep{4}{Choose one global determinant}
		For odd $p$ take $\chi=1$. When $K$ is a number field, lift the
		two eigenspaces of complex conjugation over $W(k)$ at each
		real prime. Complex primes impose no condition.
		
		Suppose that $p=2$. At each finite $v\in S$ of odd residue
		characteristic prescribe the quadratic factor obtained in
		Step~3. This accounts for every prime in $S$ when $K$ is a
		function field.
		
		When $K$ is a number field, prescribe the trivial character
		at the dyadic primes. At a real prime with $m$ residual Jordan
		blocks of size two use
		$\left(\begin{smallmatrix}1&1\\0&-1\end{smallmatrix}\right)$
		on each such block and choose either sign on the remaining lines.
		Thus the multiplicity $b$ of $-1$ may be any integer in $[m,n-m]$.
		Prescribe the sign $(-1)^b$ at this prime.
		
		In both cases $\operatorname{char}K\ne2$, so the local quadratic
		characters correspond to square classes. The square classes are
		open by Hensel's lemma at finite primes and by the sign
		description at real primes. By weak approximation choose
		$a\in K^\times$ in the prescribed square classes.
		For number fields see \cite[Chap.~II, Theorem~3.4]{Neukirch}.
		For function fields, delete a prime outside $S$ from the
		projective curve and apply the Chinese remainder theorem on
		the resulting affine curve after clearing denominators.
		The action on $\sqrt a$ gives the desired character $\chi$.
		
		\proofstep{5}{Treat the additional primes ramified in $\chi$}
		Put $S_0=S\cup\operatorname{Ram}(\chi)$. If $v\in S_0\setminus S$,
		then $p=2$ and $\rhobar|_{G_v}$ is unramified. We wish to twist
		just one Frobenius eigenline by $\chi$ without changing the
		residual representation. We therefore seek a lift $A$ of
		Frobenius with Teichm\"uller determinant and a rank-one
		projector $D$ over the fraction field commuting with $A$ such
		that $2D$ has entries in the maximal ideal.
		Indeed, writing $\nu:G_v\to\widehat\Z$ for the unramified
		quotient sending Frobenius to $1$, we can then take
		\[
		g\longmapsto A^{\nu(g)}\bigl(I+(\chi(g)-1)D\bigr).
		\]
		This representation is integral, reduces to $\rhobar|_{G_v}$ and has
		determinant $[\det\rhobar]\chi$.
		
		Put residual Frobenius in Jordan form after extending $k$.
		We construct $D$ on one block and lift the other blocks with
		Teichm\"uller diagonal entries. For a block of size one take
		the ordinary projection. Otherwise write $j\ge2$ for the size
		of the chosen block and $\lambda$ for the eigenvalue. Choose a
		primitive $2^r$th root $\xi$ with $2^{r-1}>j$. On this block use
		$[\lambda]U$, where $U$ has diagonal
		$\xi,\xi^{-1},1,\ldots,1$, superdiagonal entries one and all
		other entries zero. Modulo the maximal ideal, $[\lambda]U$ is
		conjugate to the chosen block. The projector onto the
		$\xi$-eigenspace of $U$ is
		\[
		D=\frac{(U-\xi^{-1}I)(U-I)^{j-2}}
		{(\xi-\xi^{-1})(\xi-1)^{j-2}} .
		\]
		In the valuation with $v(\xi-1)=1$ the denominator has
		valuation $j$, whereas $v(2)=2^{r-1}>j$. Extending $D$ by
		zero on the other blocks gives the desired projector.
		
		The finitely many lifts just constructed are all defined over
		one ring $W(k)[\zeta_{p^{r_0}}]$, after enlarging $k$ and $r_0$.
		Extending scalars gives the assertion for every $r\ge r_0$.
	\end{proof}
	
	Outside $S_0$ one may lift the unramified Frobenius and correct a
	single row to give determinant $\delta(\phi)$. At finite primes
	$v$ with $\ell_v\ne p$ we shall use families with fixed inertia up to conjugacy
	and prescribed Frobenius determinant, as in Lemma~\ref{lem:local-systems}.
	For the rest of the proof we denote this initial determinant by
	$\delta_0=[\det\rhobar]\chi_0$. In Section~\ref{sec:bootstrap} we shall
	multiply $\delta_0$ by a character trivial at the initial primes.
	
	\section{Prescribing inertia and moving ramification}\label{sec:move}
	
	We separate two local requirements at an auxiliary prime. First we
	prescribe inertia and permit an arbitrary unramified correction. We
	then transfer the ramification to primes where we can also prescribe
	Frobenius. The essential calculation uses the regular
	representation of a finite quotient of $G_K$. Mapping this
	representation to the prescribed module imposes no condition
	on the residual image.
	
	Let $S$ be a nonempty finite set of primes of $K$. If $K$ is a
	number field, assume that $S$ contains all infinite primes and
	all primes above $p$. Thus every $q\notin S$ is a finite prime
	with $\ell_q\ne p$ in either case.
	
	Fix an exact sequence of finite groups and a continuous surjection
	\[
	1\longrightarrow V\longrightarrow\widetilde J
	\longrightarrow J\longrightarrow1,\qquad
	\varphi:G_{K,S}\twoheadrightarrow J,
	\]
	where $V$ is an $\Fp$-vector space. We give $V$ the
	$G_{K,S}$-action obtained by pulling back the conjugation action
	of $J$ along $\varphi$.
	One can always replace the quotient of a given lifting problem by
	the joint image of that quotient and finitely many other
	homomorphisms, by pulling back the extension. We shall use this
	observation to prescribe the determinant and the image of Frobenius
	in a cyclotomic extension.
	
	By inflation we also regard $\varphi$ as a homomorphism on $G_K$.
	Let $L/K$ be a finite Galois extension contained in the fixed
	field of $\ker\varphi$ such that $G_L$ acts trivially on $V$
	and $\mu_p$. Thus $L/K$ is unramified outside $S$ and $G_L$
	acts trivially on $V^D$. For $p=2$ suppose in addition that
	$\mu_4\subset L$. Put $\Gamma=\Gal(L/K)$. We fix a prime above
	$q$ when specifying a Frobenius element at an auxiliary prime $q$.
	
	At a prime $q\notin S$ split in $L$ we use the arithmetic Frobenius
	lift $\phi_q$ and tame inertia generator $\tau_q$ of
	Section~\ref{sec:preliminaries}. As the local actions are trivial,
	evaluation on $(\phi_q,\tau_q)$ determines each local class. The two values
	may be prescribed arbitrarily since $\mathrm{N}q\equiv1\bmod p$.
	For $x\in H^1(K_q,V)$ and $\eta\in H^1(K_q,V^D)$ we have
	\begin{equation}\label{eq:loc}
		\inv_q(x\cup\eta)=
		\langle x(\phi),\eta(\tau)\rangle-
		\langle x(\tau),\eta(\phi)\rangle .
	\end{equation}
	The mixed terms follow from \eqref{eq:fixed-frobenius-pairing}
	and graded commutativity. The square of the unramified character
	vanishes by cohomological dimension. The square of the ramified
	coordinate vanishes by graded commutativity for odd $p$. For $p=2$
	the square is the obstruction to lifting the ramified character to $\Z/4\Z$, as is
	seen from the carry in addition modulo two. The tame relation permits
	such a lift since $\mathrm{N}q\equiv1\bmod4$.
	
	\subsection{Introducing temporary primes}
	
	We call a new prime \emph{temporary} if we remove the prime
	from the ramification set after solving the current lifting problem.
	To see which obstructions we can remove in this way, consider
	two primes whose Frobenius elements agree in $J$. Every cocycle
	inflated from $J$ takes the same value on the two Frobenius
	elements. By contrast, a class outside the image of inflation
	restricts nontrivially to $\ker(G_{K,S}\to J)$. Varying Frobenius
	in this kernel detects precisely the latter classes.
	
	\begin{lemma}\label{lem:inertia}
		For each $v\in S$ fix a continuous lift $\sigma_v:G_v\to\widetilde J$ of
		$\varphi|_{G_v}$. Suppose that the associated obstruction class
		$\Omega\in H^2_c(G_{K,S},V)$ of Section~\ref{sec:obstruction}
		annihilates the image of $H^1(J,V^D)$ under inflation.
		Let $v_1,\ldots,v_t$ span $V$ over $\Fp$ and let
		$g_1,\ldots,g_t\in\varphi(G_L)$.
		
		Then there exist $2t$ distinct primes $q_i^\pm\notin S$, split completely
		in $L$, and a continuous lift
		$P:G_{K,S\cup T}\to\widetilde J$ of $\varphi$, where
		$T=\{q_i^\pm:1\le i\le t\}$, such that
		\[
		P|_{G_v}\ \text{is $V$-conjugate to }\sigma_v\quad(v\in S),\qquad
		\varphi(\phi_{q_i^\pm})=g_i,\quad P(\tau_{q_i^\pm})=\pm v_i .
		\]
		The primes in $T$ may be chosen outside any given finite set.
	\end{lemma}
	
	\begin{proof}
		We first express the obstruction functional as a sum of
		differences of evaluations. Each difference will be realized
		by imposing opposite inertia values at a pair of primes.
		
		\proofstep{1}{Choose pairs of Frobenius elements}
		Put $H=\ker\varphi$ and $X=H^1_S(V^D)$. The group $X$ is finite
		by \cite[I, Corollary~4.15]{Milne}. Inflation--restriction gives
		\[
		0\longrightarrow H^1(J,V^D)\longrightarrow X
		\longrightarrow\Hom_{\rm cont}(H,V^D).
		\]
		For $h_i\in H$ consider the functionals on $X$ given by
		$\eta\mapsto\sum_i\langle v_i,\eta(h_i)\rangle$. They form a subspace
		of $X^\vee$ since $\eta|_H$ is a homomorphism. Their common kernel
		is precisely the image of inflation, since the $v_i$ span $V$.
		By duality this subspace is the full annihilator of that image.
		
		Choose $\sigma_i^-\in G_L$ over $g_i$ and put
		$\sigma_i^+=\sigma_i^-h_i$, lifting $h_i$ to $G_K$.
		Since $G_L$ acts trivially on $V^D$, the functionals above are
		exactly the functionals
		\begin{equation}\label{eq:pair-shift}
			\eta\longmapsto\sum_i\langle v_i,\eta(\sigma_i^+)-\eta(\sigma_i^-)\rangle.
		\end{equation}
		We may therefore choose the $h_i$ so that \eqref{eq:pair-shift}
		cancels the functional given by $\Omega$, with the sign of the
		local boundary map in \eqref{eq:pair}.
		Apply Chebotarev to the quotient recording $J$ and representatives
		of a basis of $X$ to realize these evaluations at distinct primes.
		Such a quotient exists because a cocycle with values in a finite module,
		together with the action, gives a homomorphism into a finite
		semidirect product.
		
		\proofstep{2}{Compare the pairings before and after enlarging $S$}
		Choose unramified reference lifts at these primes by lifting the
		Frobenius element arbitrarily in the finite extension group. We
		claim that the functional on old dual classes is unchanged.
		Inflate the old section and pair the resulting obstruction
		with an old dual class. The global component of the cup product
		is a three-cocycle with values in $\mu_p$. If $K$ is a function
		field, then $H^3_S(\mu_p)=0$. If $K$ is a number field, then
		restriction identifies $H^3_S(\mu_p)$ with the direct sum of
		$H^3(K_v,\mu_p)$ over the real primes
		\cite[I, Theorem~4.10(c)]{Milne}. The original obstruction is
		locally trivial at these primes. Thus in either case the
		three-cocycle is a coboundary.
		Choose a two-cochain on the old group with this differential and
		subtract the associated compactly supported coboundary.
		Only local terms remain in the trace defining \eqref{eq:pair}.
		The terms at the old primes are unchanged. At a new prime,
		both the two-cochain and the unramified reference lift factor
		through the unramified quotient. Thus the local two-cocycle
		has invariant zero.
		
		\proofstep{3}{Prescribe opposite inertia values}
		Now modify the unramified reference lifts by the two prescribed
		inertia values and zero Frobenius increment. This is possible by the
		tame relation, because the action on $V$ is trivial and the norm is
		one modulo $p$. Allow all unramified increments at the new primes.
		The dual classes orthogonal to these increments are unramified there,
		hence come from the old group. Indeed, the restricted cocycle
		vanishes on each new inertia group, and thus on their closed
		normal closure since these groups act trivially. The change in the pairing with an old class is
		\eqref{eq:pair-shift} up to the common sign. The preceding choices
		make the modified obstruction orthogonal to every such class.
		Equation~\eqref{eq:correction} now gives the lift.
	\end{proof}
	
	\subsection{Moving one prime}
	
	The preceding lemma prescribes Frobenius only in the quotient
	$J$. Suppose we want to change the image of Frobenius under $P$ from
	$P(\phi_q)$ to $P(\phi_q\Delta)$. If $\Delta$ is a product of
	commutators in $G_L$, every cocycle with coefficients trivial
	over $L$ takes the same value on $\phi_q$ and $\phi_q\Delta$,
	since every such cocycle restricts to a homomorphism on $G_L$. Thus the duality
	calculation allows us to replace $q$ by primes with this new
	Frobenius. We must also control the ramification at these primes.
	
	\begin{lemma}\label{lem:move}
		Let $q\notin S$ split completely in $L$, and let
		$P:G_{K,S\cup\{q\}}\to\widetilde J$ be a continuous lift of
		$\varphi$. Put $v=P(\tau_q)\in V$. Let $F/K$ be a finite Galois
		extension containing $L$ through which $P$ factors. Fix a lift
		$\phi_q$ of Frobenius and an element $\Delta\in[G_L,G_L]$.
		Put $\sigma=\phi_q\Delta$.
		
		Then there exist a set $T$ of $p+1$ distinct primes outside $S\cup\{q\}$,
		unramified in $F$ and split completely in $L$, and a continuous
		cocycle $z\in Z^1(G_{K,S\cup\{q\}\cup T},V)$ with the following
		properties.
		\begin{enumerate}
			\item The lift $P'(g)=z(g)P(g)$ is unramified at $q$ and
			$P'|_{G_x}$ is $V$-conjugate to $P|_{G_x}$ for each $x\in S$.
			\item At each $u\in T$ one can choose a prime above $u$ and a
			Frobenius lift $\phi_u$ such that
			\[
			\phi_u|_F=\sigma|_F,\qquad z(\phi_u)=0,\qquad
			P'(\tau_u)=v .
			\]
			In particular $P'(\phi_u)=P(\sigma)$.
		\end{enumerate}
		The primes in $T$ may be chosen outside any given finite set.
	\end{lemma}
	
	The same argument also prescribes inertia in the absence of any
	initial ramification at an auxiliary prime. In this case we use
	coefficients of higher exponent to choose a
	first-order deformation together with a lift of the determinant character.
	
	\begin{lemma}\label{lem:start}
		Let $m=p^a$, $a\ge1$, and suppose $\mu_m\subset L$. Let $V$ be
		any finite $(\Z/m\Z)[\Gamma]$-module, $v\in V$, and $F/K$ any
		finite Galois extension containing $L$. Then there exist a set $T$
		of $p+1$ distinct primes outside $S$ split completely in $F$ and
		a continuous cocycle $z\in Z^1(G_{K,S\cup T},V)$ such that
		\[
		[z|_{G_x}]=0\quad(x\in S),\qquad
		z(\tau_u)=v,\quad z(\phi_u)=0\quad(u\in T)
		\]
		for suitable choices of primes above $u$ and Frobenius lifts.
		The primes in $T$ may be chosen outside any given finite set.
	\end{lemma}
	
	\begin{proof}[Proof of Lemmas~\ref{lem:move} and~\ref{lem:start}]
		We will construct cocycles $d_i$, each ramified at one new
		prime $q'_i$. The difficulty is that we can prescribe
		$d_i(\tau_{q'_i})$ but initially have no control over
		$d_i(\phi_{q'_i})$. We will choose the values
		$d_j(\phi_{q'_i})$ for $j\ne i$ so that the sum of the cocycles
		has the required Frobenius values. Only two other cocycles
		will be needed at each prime. This explains the cycle of $p+1$
		primes in the last step.
		
		\proofstep{1}{Work in the regular representation}
		In Lemma~\ref{lem:move} take $m=p$. In Lemma~\ref{lem:start}
		omit $q$ and all terms involving $q$, and take $\sigma=1$.
		Enlarge $S$ to contain the ramification of $F$ apart from $q$ when
		present. At the end, local triviality at the primes added to $S$
		gives descent to the originally required group.
		
		Write $A=\Z/m\Z$ and $\chi=\epsilon_p\bmod m$. Choose $\tau$
		to multiply a fixed $m$th root of a uniformizer by $\xi_m$,
		where $\xi_m^{m/p}=\xi_p$, and identify $1/m$
		with $1\in A$ in the local invariant. At split primes the mixed
		terms in \eqref{eq:loc} hold with these coefficients by the same
		unramified cyclic algebra calculation. For $m>p$ we only need the mixed terms, since the case of
		Lemma~\ref{lem:start} has no prime $q$ and at every other
		auxiliary prime one of the two local classes in the calculation
		will be unramified.
		
		We work with the regular representation $U=A[\Gamma]$ and the
		dual $U^D=\Hom_A(U,\mu_m)$. The advantage of $U$ is that for any
		$v'\in V$ there is an $A[\Gamma]$-linear map $U\to V$ sending the
		identity basis vector $e_0$ to $v'$. Put
		\[
		\gamma^\dagger=\chi(\gamma)\gamma^{-1}
		\qquad(\gamma\in\Gamma),
		\]
		extending linearly. The map $\dagger$ is an anti-involution of $U$. For the
		natural pairing with $U^D$ we have
		$\langle e_0,\gamma\psi\rangle=\langle\gamma^\dagger,\psi\rangle$.
		
		\proofstep{2}{Prescribe the values at the other primes}
		Seek a $U$-valued cocycle $d$ with local class zero on $S$,
		with $(d(\tau_q),d(\phi_q))=(-e_0,0)$, and with inertia $e_0$ at
		one new prime $q'$ of Frobenius $\sigma$ in $F$. We require $d$ to be
		unramified outside $S\cup\{q,q'\}$. Suppose we already have solutions
		$d_j$ with distinct new primes $q'_j$. Given arbitrary
		$A_j=\sum_\gamma a_{j\gamma}\gamma\in U$, we may find a further
		solution satisfying
		\begin{equation}\label{eq:cross}
			d_j(\phi_{q'})=A_j,\qquad d(\phi_{q'_j})=A_j^\dagger .
		\end{equation}
		Set $S'=S\cup\{q\}\cup\{q'_j\}_j$. In the
		finite quotient recording $F$, the $d_j$, and representatives of
		all classes of the finite group $H^1_{S'}(U^D)$, prescribe the image of
		\[
		\sigma\prod_{j,\gamma}
		\widetilde\gamma\,\tau_{q'_j}^{a_{j\gamma}}\widetilde\gamma^{-1},
		\]
		where $\widetilde\gamma$ lifts $\gamma$ to $G_K$ and the
		exponents are represented by integers. Chebotarev gives $q'$
		outside any prescribed finite set. The new factors
		are trivial in $\Gal(F/K)$. The cocycles restrict to homomorphisms
		on $G_L$, so they vanish on $\Delta$. For $g\in G_L$ we have
		$d_j(\widetilde\gamma g\widetilde\gamma^{-1})=\gamma d_j(g)$.
		Since $d_j(\phi_q)=0$ and $d_j(\tau_{q'_i})$ equals $e_0$ if
		$i=j$ and zero otherwise, this gives the first equality of
		\eqref{eq:cross}. For a dual class $\psi\in H^1_{S'}(U^D)$ the
		same computation gives
		\[
		\langle e_0,\psi(\phi_{q'})\rangle
		=\langle e_0,\psi(\phi_q)\rangle+
		\sum_j\langle A_j^\dagger,\psi(\tau_{q'_j})\rangle .
		\]
		By \eqref{eq:loc} the displayed identity is the reciprocity
		condition for the second equality of \eqref{eq:cross} with
		zero inertia at the $q'_j$. To see that the condition suffices,
		apply \cite[Theorem~6.2, (6.2.1)]{Ces} with zero local conditions
		on $S'$ and the unramified condition at $q'$.
		The actions on $U$ and $U^D$ factor through $\Gamma$ since
		$\mu_m\subset L$. As $L/K$ is unramified outside $S$, both
		modules extend to finite \'etale group schemes over
		$\Spec\OO_{K,S'\cup\{q'\}}$, where $m$ is invertible. The local
		cohomology groups in degree one are finite, so the chosen
		conditions are open and compact. The dual conditions are
		unrestricted on $S'$ and unramified at $q'$,
		so their global classes descend to $G_{K,S'}$. Exactness and
		the displayed equality give $d$, also when the initial list
		is empty.
		
		\proofstep{3}{Make the values $d_i(\phi_{q'_i})$ equal}
		After a finite list of choices, fix the values in \eqref{eq:cross}
		against that list and exclude any finite set of primes. Let
		$\mathcal B\subset U$ be the set of possible values
		$d(\phi_{q'})$ at the next prime. Step~2 gives
		$\mathcal B\ne\varnothing$. Choose the list, the prescribed
		values and the excluded set so that $|\mathcal B|$ is minimal.
		Fix $B\in\mathcal B$.
		
		Now retain all these requirements. Adding further primes to
		the list and prescribing values against the additional cocycles
		can only shrink $\mathcal B$. Minimality forces equality.
		We can therefore construct as many new cocycles as we please
		with $d_i(\phi_{q'_i})=B$, while retaining full freedom in
		\eqref{eq:cross} between the new cocycles. Only these new
		cocycles will enter the sum.
		
		\proofstep{4}{Determine the constraint on $B$}
		In view of \eqref{eq:cross}, two neighbours in a cycle can
		contribute $-C$ and $-C^\dagger$ at each prime. A multiple of
		inertia can be removed by changing the Frobenius lift. Thus,
		with $Z=Ae_0$, we need precisely the following inclusion.
		\begin{equation}\label{eq:norm}
			B\in(1+\dagger)U+Z .
		\end{equation}
		To prove \eqref{eq:norm}, let $\ell:U\to A(1)$ be any
		$A$-linear functional vanishing on $(1+\dagger)U+Z$. Then
		$\ell(x^\dagger)=-\ell(x)$, so $\beta(x,y)=\ell(x^\dagger y)$
		is skew-symmetric. Since $\gamma^\dagger\gamma=\chi(\gamma)e_0$
		for every $\gamma\in\Gamma$, we have
		$\beta(\gamma,\gamma)=0$ on the chosen basis and
		$\beta(\gamma x,\gamma y)=\chi(\gamma)\beta(x,y)$.
		Thus $\beta$ is equivariant and alternating, including for $p=2$.
		
		We use $\beta$ as the commutator pairing of a central extension
		of $U$ by $\mu_m$. Take a lift of order $m$ of each basis vector
		and prescribe the commutators by $\beta$. These relations give
		the required extension. Indeed, collection in any fixed order
		gives at most $m|U|$ elements. Equality follows by realizing
		the relations on $U\times\mu_m$, in additive notation, with product
		\[
		(x,z)(y,z')=(x+y,z+z'+b(x,y)),
		\]
		where $b$ is the strictly upper triangular part of $\beta$ in that
		order. The presentation is preserved by the permutation of the
		lifts by $\Gamma$ and the cyclotomic action on the kernel.
		
		Denote the extension by $\widetilde U$. Pull back
		$\widetilde U\rtimes\Gamma\to U\rtimes\Gamma$ along
		$g\mapsto(d(g),g|_L)$ for a solution with value $B$. The kernel of the extension is
		$\mu_m$, so the obstruction belongs to $H^2(K,\mu_m)$. At every
		prime of $S$ the local homomorphism is conjugate to one with zero
		$U$-coordinate, and therefore lifts. At $q$ the inertia value has
		a lift of order $m$ and we lift the Frobenius value by the identity.
		These choices satisfy the tame relation. Away from $S,q,q'$ the
		obstruction is unramified and hence locally zero. Global reciprocity
		for the Brauer group gives vanishing at $q'$ as well.
		
		At $q'$ the action on $U$ and $\mu_m$ is trivial. Every lift of $e_0$ has order $m$,
		since the kernel is central of exponent $m$. The local lift to
		$\widetilde U$ kills wild inertia and the prime-to-$p$ factors of
		tame inertia because $\widetilde U$ is a $p$-group. The tame
		relation forces the two images to commute, as
		$\mathrm{N}q'\equiv1\bmod m$. Thus
		$\beta(B,e_0)=\ell(B^\dagger)=-\ell(B)=0$. This proves \eqref{eq:norm},
		since every finite $A$-module is a direct sum of cyclic modules
		and homomorphisms to $A(1)$ separate points on each summand.
		
		\proofstep{5}{Cancel the Frobenius values around a cycle}
		Write $B=C+C^\dagger+b e_0$ by \eqref{eq:norm}. A cycle
		needs at least three vertices. In Lemma~\ref{lem:move} the
		number of vertices must also be $1\bmod p$ so that the sum
		cancels the original inertia. We therefore choose $p+1$
		solutions indexed by $\Z/(p+1)\Z$ with common value $B$.
		In \eqref{eq:cross} prescribe
		\[
		d_i(\phi_{q'_{i+1}})=-C,\qquad
		d_{i+1}(\phi_{q'_i})=-C^\dagger ,
		\]
		and zero between nonadjacent indices. Each prime occurs once
		on either side of an edge. Thus $d=\sum_i d_i$ satisfies
		\[
		d(\tau_{q'_i})=e_0,\qquad
		d(\phi_{q'_i})=B-C-C^\dagger=b e_0 .
		\]
		Replacing $\phi_{q'_i}$ by $\phi_{q'_i}\tau_{q'_i}^{-b}$ makes
		the second value zero and preserves the image in $\Gal(F/K)$.
		
		In both lemmas take for $z$ the image of $d$ under the map
		$U\to V$ sending $e_0$ to $v$. In Lemma~\ref{lem:move} we have
		$z(\tau_q)=-(p+1)v=-v$, which cancels the original inertia.
		At the primes in $S$ the local coboundaries give conjugacy by
		elements of $V$.
	\end{proof}
	
	When several temporary primes occur, apply Lemma~\ref{lem:move}
	successively. At each step include the remaining temporary primes
	and all their replacements in the set $S$. At such primes the
	action on $V$ is trivial, so a cocycle with zero local class
	vanishes on the decomposition group. The Frobenius values already
	arranged at these primes are consequently preserved.
	
	\section{A finite approximation in positive characteristic}\label{sec:bootstrap}
	
	We return to the global field $K$ and the representation
	$\rhobar$ of Theorem~\ref{thm:main}. We shall construct a lift $P_h$ modulo $\pi^h$ for any given
	$h\ge3$ such that
	\[
	P_h\bigl(\ker(\rhobar,\delta,\epsilon_p)\bigr)
	=\ker\bigl(\SL_n(\OO/\pi^h)\longrightarrow\SL_n(k)\bigr),
	\qquad \delta\bmod\pi^h=\det P_h.
	\]
	Here we are free to choose $\OO$ and a finite-order lift $\delta$
	of $\det\rhobar$. The group on the right is the first congruence
	subgroup of $\SL_n(\OO/\pi^h)$. We obtain generators of this group from the
	images of inertia at auxiliary primes. In particular, the argument
	will work even if $\rhobar$ is trivial.
	
	\subsection{Congruence subgroups}
	
	The following calculation explains the role of the diagonal
	inertia matrices. Brackets with a diagonal matrix recover every
	off-diagonal direction without division by $2$ or $n$.
	
	Let $R$ be a complete Noetherian local ring with maximal ideal
	$\mathfrak m$ and residue field $k$. For $i\ge1$, put
	\[
	I_i=\mathfrak m^i/\mathfrak m^{i+1},\qquad
	\Gamma_i(R)=\ker(\SL_n(R)\longrightarrow\SL_n(R/\mathfrak m^i)).
	\]
	For $g\equiv I\bmod\mathfrak m^i$, the term of degree $i$ of $g$
	is the class of $g-I$ in $I_i\otimes_k\mathfrak{gl}_n(k)$.
	The terms of degree $i$ of $\Gamma_i(R)$ form
	$I_i\otimes_k\mathfrak{sl}_n(k)$. Indeed, the determinant gives
	the trace condition. Conversely, given a trace-zero term we may
	correct the determinant of a lift by rescaling one row without
	changing the term of degree $i$.
	
	\begin{lemma}\label{lem:graded}
		Let $r\ge1$ and let $B$ be a subgroup of $\GL_n(R)$ congruent
		to $I$ modulo $\mathfrak m^r$. Suppose the terms of degree $r$ of $B$
		contain $I_r\otimes_k\mathfrak{sl}_n(k)$ and $x\otimes E_{ii}$ for $1\le i\le n$
		and all $x$ in a $k$-basis of $I_r$. Then
		\[
		\overline{[B,\Gamma_s(R)]}=\Gamma_{r+s}(R)\qquad(s\ge1).
		\]
		Suppose in addition that $r=1$. Then
		$\overline{[B,B]}=\Gamma_2(R)$, and every closed subgroup
		of $\Gamma_1(R)$ normalized by $B$ and mapping onto
		$\Gamma_1(R)/\Gamma_2(R)$ is equal to $\Gamma_1(R)$.
	\end{lemma}
	
	\begin{proof}
		Let $D$ be any subgroup congruent to $I$ modulo $\mathfrak m^s$
		whose terms of degree $s$ contain $I_s\otimes_k\mathfrak{sl}_n(k)$. Taking a
		commutator induces the Lie bracket on the associated graded ring.
		Indeed, for $X,Y$ with entries in $\mathfrak m^r,\mathfrak m^s$,
		respectively, one has
		$[I+X,I+Y]\equiv I+XY-YX\bmod\mathfrak m^{r+s+1}$.
		The multiplication map $I_r\otimes_k I_s\to I_{r+s}$ is onto.
		Since, for $a\ne b$ and $u\in k$,
		\begin{equation}\label{eq:brackets}
			[E_{aa},uE_{ab}]=uE_{ab},\qquad
			[uE_{ab},E_{ba}]=u(E_{aa}-E_{bb}),
		\end{equation}
		$[B,D]$ maps onto $\Gamma_{r+s}(R)/\Gamma_{r+s+1}(R)$.
		This argument also applies when $p$ divides $n$.
		
		Taking $D=\Gamma_j(R)$ for all $j\ge s$ proves the first
		assertion by successive approximation. For $r=1$ start with
		$D=B$ and iterate $D\mapsto[B,D]$. The successive groups give
		all graded pieces from degree two on. Starting instead with
		the closed subgroup in the last assertion gives all pieces
		from degree one on, and the normalizing hypothesis keeps every
		successive group in that subgroup.
	\end{proof}
	
	\subsection{The initial local data}\label{sec:initial}
	
	Choose an admissible set for $\rhobar$. If $K$ is a function
	field and $\rhobar$ is everywhere unramified, we may start with
	a single prime. Apply Proposition~\ref{prop:local-coefficients}
	to obtain $S_0$, the common determinant
	$\delta_0=[\det\rhobar]\chi_0$ and integral local lifts at the
	primes of $S_0$. Fix the residue field $k$ and the lifts at some
	level $r_0$. In particular, the desired height can be chosen
	after we have fixed $k$.
	
	For any integer $h\ge3$ choose $r\ge\max(3,r_0)$ such that
	\[
	\OO=W(k)[\zeta_{p^r}],\qquad \pi=\zeta_{p^r}-1,\qquad
	e=v_\pi(p)>h,\qquad p^{r-r_0}\ge h .
	\]
	All the initial local lifts have constant reduction modulo $\pi^h$,
	since the old parameter $\zeta_{p^{r_0}}-1$ has valuation
	$p^{r-r_0}$ in $\OO$. We identify
	$\OO/\pi^h$ with $k[t]/(t^h)$ by $t\mapsto\pi$.
	In particular, $\delta_0\bmod\pi^h$ is the constant lift of
	$\det\rhobar$.
	
	\subsection{Independent variables and marked primes}
	
	In the end we need only one variable $t$, corresponding to $\pi$.
	For the induction we use several variables. This allows us to
	choose among many first-order deformations at the next step without
	losing any of the inertia matrices we need.
	
	For $d\ge1$ and $2\le j\le h$, put
	\[
	A_{d,j}=k[X_1,\ldots,X_d]/(X_1,\ldots,X_d)^j.
	\]
	Choose a set $\mathcal N$ of rank-one square-zero matrices spanning
	$\mathfrak{sl}_n(k)$ over $\Fp$. For instance, take all nonzero
	$k$-multiples of $E_{ab}$ and
	$(e_a-e_b)(e_a^*+e_b^*)$ for $a\ne b$. The second matrix is
	$E_{aa}-E_{bb}+E_{ab}-E_{ba}$, so these matrices also give every
	diagonal difference. For the diagonal matrices we use
	\[
	\mathcal P(X)=\{I+XE_{aa}:1\le a\le n\}.
	\]
	These matrices have determinant $1+X$. They give the first
	bracket in \eqref{eq:brackets} for all $n$ and $p$.
	
	For each $i$ we choose a distinct auxiliary prime for every matrix
	$I+X_iN$ and $I+X_iE_{aa}$ and prescribe this matrix as the image
	of a tame inertia generator. We call these primes \emph{marked}.
	A prime with prescribed inertia $I+X_iE_{aa}$ is called a
	\emph{diagonal prime}. We keep at least one prime of each type
	throughout the construction.
	
	\begin{proposition}\label{prop:many-variables}
		Fix $h,r,S_0,\delta_0$ as in Section~\ref{sec:initial}.
		Let $d\ge1$ and $2\le j\le h$. Then there exist a finite set
		$S\supseteq S_0$, a continuous lift
		$P_{d,j}:G_{K,S}\to\GL_n(A_{d,j})$ of $\rhobar$, characters
		$\theta_i:G_{K,S}\to\Z/p^r\Z$ for $1\le i\le d$, and continuous
		local lifts $\sigma_v:G_v\to\GL_n(A_{d,h})$ for $v\in S$
		with the following properties.
		\begin{enumerate}
			\item The reduction of $\sigma_v$ to $A_{d,j}$ is conjugate to
			$P_{d,j}|_{G_v}$ by a matrix reducing to $I$ over $k$. The
			determinants of $P_{d,j}$ and $\sigma_v$ are given, at their
			respective precisions, by
			\[
			\det\rhobar\prod_{i=1}^d(1+X_i)^{\theta_i},
			\]
			where $\det\rhobar$ is viewed as a constant character.
			\item At $v\in S_0$, $\sigma_v$ is the constant lift of
			$\rhobar|_{G_v}$ and all the $\theta_i$ are trivial on $G_v$.
			\item Every $q\in S\setminus S_0$ splits completely in the
			compositum of $K(\mu_{p^r})$ and the field cut out by
			$(\rhobar,\delta_0)$. The lift $\sigma_q$ is tame. For a suitable
			choice of $\phi_q,\tau_q$ one has $\sigma_q(\phi_q)=I$,
			$\theta_i(\phi_q)=0$ for all $i$, and the local values on inertia are as follows.
			\[
			\begin{array}{ll}
				\sigma_q(\tau_q)=I+cX^\alpha N, & \theta_i(\tau_q)=0\quad(\text{all }i),\\
				\sigma_q(\tau_q)=I+X_lE_{aa}, & \theta_i(\tau_q)=\delta_{il}\quad(\text{all }i).
			\end{array}
			\]
			Here $c\in\Fp$, $1\le|\alpha|<h$, $N\in\mathcal N$, $1\le l\le d$
			and $1\le a\le n$. For each $i$ all the matrices $I+X_iN$
			and $I+X_iE_{aa}$ occur at distinct marked primes.
		\end{enumerate}
	\end{proposition}
	
	\begin{proof}
		The local formulas give homomorphisms at height $h$. In fact
		$(1+X_i)^{p^r}=1$ since $p^r\ge h$, and the matrices
		$I+cX^\alpha N$ have order dividing $p$. Since $q$ splits
		completely in $K(\mu_{p^r})$, we have
		$\mathrm Nq\equiv1\bmod p^r$. Thus the tame relation with
		Frobenius $I$ holds at every auxiliary prime.
		
		We refer to reduction to $A_{d,j}$ as reduction to height $j$.
		We induct on $j$, proving the assertion for all finite $d$ at
		each height. Thus the number of variables at the previous height
		can be chosen after we have fixed $d$.
		
		\proofstep{1}{Prescribe the terms of degree one}
		Let $j=2$ and let $L$ be the compositum of the field cut out by
		$\rhobar$ and $K(\mu_{p^r})$. Treat the specified inertia matrices
		one at a time. Write $C$ for the coefficient of $X_i$ in the
		current matrix. Use Lemma~\ref{lem:start} with $m=p^r$ and
		\[
		V=\{(X,b)\in\mathfrak{gl}_n(k)\oplus\Z/p^r\Z:
		\tr X=b\bmod p\}.
		\]
		Here $\Fp$ is viewed as a subfield of $k$. The action on $X$ is
		conjugation by $\rhobar$, and that on $b$ is trivial.
		For $C\in\mathcal N$ choose $v=(C,0)$, and for $C=E_{aa}$
		choose $v=(C,1)$. The two projections of the cocycle give a matrix
		cocycle and a character. The trace condition says exactly that the character
		prescribes the determinant to first order, since
		$\det(I+X_i X)=1+X_i\tr X$ modulo $X_i^2$.
		
		At each application require the class to be locally zero at all
		preceding primes. Require the new primes to split in the fields
		recording $L,\delta_0$ and all preceding cocycles, including the
		characters just constructed. At a preceding split prime a local
		coboundary is zero. At a later prime the earlier cocycles vanish
		by splitting. Retain every new prime and mark one for the current
		matrix. For each $i$, add all the characters obtained for that variable
		to form $\theta_i$. The local values of $\theta_i$ are as
		prescribed, since every coboundary with values in the trivial
		module $\Z/p^r\Z$ is zero.
		
		If $c_i$ denotes the sum of the matrix cocycles for $X_i$, then
		\[
		g\longmapsto \Bigl(I+\sum_i X_i c_i(g)\Bigr)\rhobar(g)
		\]
		is the desired representation. Indeed the ideal $(X_1,\ldots,X_d)$ has
		square zero, so the determinant multiplier is
		$1+\sum_i X_i\tr(c_i)$. At the initial primes the sum of the local
		coboundaries is again a coboundary, giving agreement up to
		conjugation with the constant local lifts.
		
		\proofstep{2}{Specialize several copies of the variables}
		To pass from height $j$ to height $j+1$, we must first make
		the obstruction vanish on the classes coming from the finite
		image. Lemma~\ref{lem:inertia} will then handle all other classes.
		We need a specialization that solves these equations and still
		retains every prescribed inertia direction.
		
		Fix $j<h$ and $d$. Apply the induction hypothesis to $s$ copies of
		the $d$ variables, with $s$ to be chosen. For each
		$c\in\{0,1\}^s$ specialize by
		\begin{equation}\label{eq:binary-blocks}
			X_{il}\longmapsto c_lY_i \qquad (1\le i\le d,\ 1\le l\le s).
		\end{equation}
		Using the same $c_l$ for all $i$ is crucial. One index with
		$c_l=1$ retains every required type of marked prime. If a
		monomial contains a variable sent to zero, the corresponding
		local inertia becomes trivial. Take
		$\theta_i=\sum_l c_l\theta_{il}$, which preserves the prescribed
		local values by disjointness of the supports and local triviality
		at the other primes. Lift the conjugating matrices to height $h$
		before specializing so that the local targets agree exactly at
		height $j$. Keep the same set $S$ for all $c$.
		
		\proofstep{3}{Write a fixed number of equations}
		Let $W_j$ be the space of homogeneous forms of degree $j$ in the
		$Y_i$. The lifting kernel with prescribed determinant is
		$V=\mathfrak{sl}_n(k)\otimes_k W_j$, acted on through $\rhobar$.
		Write $J_c$
		for the map recording the specialized representation of height
		$j$, $\delta_0$, the cyclotomic character modulo $p^r$ and
		the $d$ characters $\theta_i$. All the maps $J_c$ take values in
		a fixed finite product $\mathcal J$ independent of $s$. The
		coordinates of $J_c$ specify the determinant at height $j+1$.
		
		The subgroup $\im J_c$ may depend on $c$. To avoid choosing
		a new list of cocycles for every $c$, we test against all
		functions on $\mathcal J$. Fix one rule for lifting a matrix
		and correcting the determinant in one row. Require the rule to
		preserve constant matrices when the prescribed determinant is
		constant. Let $\omega_c$ denote the resulting cocycle
		\eqref{eq:obstruction}, including all local terms.
		Extend the pairing \eqref{eq:pair} on cocycle representatives
		to an $\Fp$-bilinear form $\mathcal B$ on the ambient cochains.
		The same extension works for all $c$, since $S$ and the action
		on $V$ are fixed. Consider the equations
		\[
		F_f(c)=\mathcal B(\omega_c,f\circ J_c)=0
		\qquad(f:\mathcal J\to V^D,\ f(1)=0).
		\]
		Every cocycle on $\im J_c$ extends as a function to $\mathcal J$,
		so these equations imply the required orthogonality. The number
		of equations is independent of $s$. At $c=0$ all representations
		and local lifts are constant, so $\omega_0=0$.
		
		\proofstep{4}{Find a nonzero solution}
		We show that the multilinear degrees of the $F_f$ on
		$\{0,1\}^s$ are bounded independently of $s$. The matrix entries
		after specialization, including the entries of the local lifts,
		have degree at most $h-1$. For the character values we use the
		injection
		\[
		\Z/p^r\Z\longrightarrow
		\bigl(\Fp[Z]/(Z^{p^r})\bigr)^\times,\qquad
		a\longmapsto(1+Z)^a .
		\]
		Indeed, $1+Z$ has order $p^r$, since $(1+Z)^{p^{r-1}}=1+Z^{p^{r-1}}\ne1$
		and $(1+Z)^{p^r}=1$. For a fixed $g$ write
		$a_l=\theta_{il}(g)$. Then
		\[
		(1+Z)^{\theta_i(g)}
		=\prod_{l=1}^s\bigl(1+c_l((1+Z)^{a_l}-1)\bigr).
		\]
		Each time we select a term containing $c_l$ in this product
		we gain at least one power of $Z$. Hence the coefficient of $Z^b$ has degree at most $b$ in
		the $c_l$, regardless of the number of factors.
		
		All further operations at a fixed tuple of group elements,
		including recovery of the character from the displayed injection,
		the choice of section and evaluation of $f$, are functions on
		fixed finite sets. In $\Fp$-coordinates such functions are
		polynomials of bounded degree. This gives a uniform degree
		bound for $\omega_c$ and $f\circ J_c$ as cochains. Indeed, the
		coefficients of the unique multilinear expansion are successive
		differences at the origin, and taking differences commutes with
		evaluation. Bilinearity now gives a uniform bound for $F_f$.
		If the origin were the only common zero, we would have
		\[
		\prod_f(1-F_f(c)^{p-1})=\prod_{l=1}^s(1-c_l)
		\qquad(c\in\{0,1\}^s).
		\]
		The left side has bounded multilinear degree, whereas the right
		side has degree $s$. Taking $s$ sufficiently large proves the claim.
		
		\proofstep{5}{Correct Frobenius at the temporary primes}
		For this $c$, apply Lemma~\ref{lem:inertia} with
		$J=\im J_c$, using the generators $Y^\alpha N$ of $V$
		with $|\alpha|=j$, and taking every prescribed element of $J$
		to be the identity. At each temporary prime the
		resulting representation has Frobenius $I+B$ for some $B\in V$.
		We can cancel this error by a commutator product as required by
		Lemma~\ref{lem:move}.
		
		Let $P$ denote the lift just obtained over $R=A_{d,j+1}$ and
		let $L$ be the compositum of the field cut out by $\rhobar$ and
		$K(\mu_{p^r})$. The marked inertia elements belong to $G_L$.
		Their terms of degree one are unchanged by the local conjugations,
		so $P(G_L)$ satisfies Lemma~\ref{lem:graded} with $r=1$.
		As $j\ge2$ and $B$ is traceless of degree $j$, we have
		\[
		I-B\in\Gamma_j(R)\subseteq\Gamma_2(R)
		=P([G_L,G_L]).
		\]
		These commutators are trivial in $J_c$ since $I-B$ reduces to
		$I$ at height $j$ and all the other coordinates are characters.
		
		Apply Lemma~\ref{lem:move} at each temporary prime, using
		the current representation to choose the commutators. Take $F$
		to record this representation and all coordinates of $J_c$. The
		chosen commutators change the matrix $I+B$ to $I$, leaving
		all the coordinates of $J_c$ trivial. The degree-one terms of
		the representation remain unchanged. Discard each temporary prime
		once the representation becomes unramified there. At the replacement primes we may take Frobenius
		$I$ and inertia $I+bY^\alpha N$, which give the required local
		targets through height $h$. Here $b=\pm1$ is the coefficient
		of the old inertia term. The characters $\theta_i$
		vanish on the new decomposition groups, since each $\theta_i$
		is unramified there and takes value zero on Frobenius. At old primes
		lift the new conjugating matrices to height $h$. This completes
		the induction.
	\end{proof}
	
	\subsection{Specialization and the congruence image}
	
	Apply Proposition~\ref{prop:many-variables} with $j=h$, $d=1$
	and send $X_1$ to $\pi$. The diagonal factor $1+X_1$ becomes
	$\zeta_{p^r}$. Set $\delta=\delta_0\zeta_{p^r}^{\theta_1}$.
	Denote the resulting global representation by $P_h$. The diagonal
	local matrices lift by the same formulas, since $1+\pi$ has order
	$p^r$ and the norms are $1\bmod p^r$. For an inertia matrix $I+yN$ with $N\in\mathcal N$,
	choose a basis in which $N=E_{12}$ and lift the basis integrally.
	Lift $y$ to $\OO$, keeping the same notation. In this basis take
	inertia $I+yE_{12}$ and Frobenius
	$\operatorname{diag}(b,b^{-1},1,\ldots,1)$, where
	$b^2=\mathrm N q$ in $1+p\Zp$ for odd $p$, or $1+4\Z_2$
	for $p=2$. Such a root exists by Hensel's lemma, as the norm is
	$1\bmod p^r$ and $r\ge3$. Factoring $b^2-1$ gives
	$v_\pi(b-1)\ge(r-1)e>h$, even at $p=2$.
	These matrices satisfy the tame relation and give the prescribed
	reduction. Where the auxiliary local target is trivial, take the trivial lift. The
	initial primes use the local lifts fixed above. Lifting the local
	conjugating matrices to $\OO$ makes all reductions agree exactly
	with $P_h$.
	
	The following observation applies to $P_h$ and to all the lifts
	constructed below. In particular, the congruence image depends
	only on the first-order terms at the marked primes.
	
	\begin{lemma}\label{lem:marked}
		Let $m\ge2$ and let $P_m:G_K\to\GL_n(\OO/\pi^m)$ be a continuous
		lift of $\rhobar$ with determinant $\delta\bmod\pi^m$. Suppose
		$P_m(\tau_q)\equiv P_h(\tau_q)\bmod\pi^2$ at every marked prime
		of the above construction. Then
		\[
		P_m(\ker(\rhobar,\delta,\epsilon_p))
		=\Gamma_1(\OO/\pi^m).
		\]
	\end{lemma}
	
	\begin{proof}
		Put $B=P_m(\ker\rhobar)$ and $C=P_m(\ker(\rhobar,\delta,\epsilon_p))$.
		The inertia generators giving $I+\pi N$ belong to
		$\ker(\rhobar,\delta,\epsilon_p)$, since the full determinant
		and the cyclotomic character are unramified at these primes.
		Thus $C$ maps onto the first graded piece of $\Gamma_1(\OO/\pi^m)$.
		The group $B$ normalizes $C$ and contains the diagonal inertia elements. Apply the last assertion of Lemma~\ref{lem:graded}.
	\end{proof}
	
	\section{Detection by diagonal inertia}\label{sec:diagonal}
	
	At each successive height $m$, Lemma~\ref{lem:inertia} leaves
	one question. How can we arrange that the obstruction annihilates
	the classes inflated from the finite image? We keep inertia fixed
	at each marked diagonal prime and vary Frobenius. By
	\eqref{eq:fixed-frobenius-pairing} these changes test the values of
	dual cocycles on inertia.
	
	We first show over $k((t))$ that a cocycle passing all these tests
	is a coboundary. Clearing denominators gives a uniform bound over
	$k[t]/(t^l)$. We can then choose $w$ \emph{before} the coefficient
	field and apply Lemma~\ref{lem:window}. The last part of this
	section explains why the same bound, up to a fixed power of $\pi$,
	works for the finite images at every height $m\ge3w$.
	
	We first work over
	$R=k[[t]]$, with fraction field $F=k((t))$. For $l\ge1$ put
	\[
	U_l=\ker\bigl(\SL_n(R)\longrightarrow\SL_n(R/t^l)\bigr),
	\qquad \mathcal C=\mathfrak{gl}_n(R)/RI,\qquad
	\mathcal C_l=\mathcal C/t^l\mathcal C .
	\]
	The action on $\mathcal C$ is by conjugation. The trace pairing
	identifies $\mathcal C$ with the $R$-dual of
	$\mathfrak{sl}_n(R)$, even when $p\mid n$. Indeed, the trace
	map on $\mathfrak{gl}_n(R)$ is split surjective, and the
	transpose of the trace map sends $1$ to $I$.
	
	As in Section~\ref{sec:bootstrap} put
	\[
	d_i=I+tE_{ii},\quad
	\mathcal P=\{d_i:1\le i\le n\},\quad
	H=\overline{\langle U_1,d_1\rangle}.
	\]
	Every $d_i$ belongs to $H$ since $d_1^{-1}d_i\in U_1$.
	A cocycle $f$ on $H$ with values in $\mathcal C$, $\mathcal C_l$ or $\mathcal C[1/t]$
	passes the \emph{diagonal tests} if the diagonal entries of any
	representative of $f(d)$ are all equal for every $d\in\mathcal P$.
	This condition is unchanged by adding a coboundary.
	
	\subsection{A rigidity lemma in both characteristics}
	The diagonal matrices chosen in Section~\ref{sec:bootstrap} have a
	second use. Conjugation by $d_i$ sends $I+xE_{ij}$ to
	$I+(1+t)xE_{ij}$. The diagonal tests will therefore imply that
	the relevant additive map in $x$ commutes with multiplication
	by $t$. This is the step that gives linearity in positive
	characteristic.
	
	We include the characteristic-zero case for use in
	Section~\ref{sec:stop}. In this subsection only,
	allow $R$ also to be the ring of integers in a finite extension
	$F$ of $\Qp$. In that case define $U_l$ using the $l$th power of
	the maximal ideal $\mathfrak m$, set $H=U_1$ and impose no diagonal
	tests. For $R=k[[t]]$ put $\mathfrak m=(t)$. In both cases put $C_F=\mathfrak{gl}_n(F)/FI$.
	
	\begin{lemma}\label{lem:diag-rational}
		Let $n\ge2$. Let $F=k((t))$ and $H=\overline{\langle U_1,d_1\rangle}$,
		or let $F/\Qp$ be finite and $H=U_1$. In either case let
		$H$ act on $C_F=\mathfrak{gl}_n(F)/FI$ by conjugation. Let
		$f:H\to C_F$ be a continuous cocycle. In the first case assume
		that the diagonal entries of $f(d_i)$ are equal for each $i$.
		Then $f$ is a coboundary. In both cases $C_F^{U_l}=0$ for
		every $l\ge1$.
	\end{lemma}
	
	\begin{proof}
		We normalize $f$ on the diagonal subgroup and then restrict
		$f$ to the elementary unipotent matrices. The main point is
		to show that on each such subgroup the parameter is multiplied
		by a scalar.
		
		\proofstep{1}{Normalize the cocycle on diagonal matrices}
		Let $A$ be the diagonal subgroup of $H$. Choose $a_0\in A$ with
		distinct entries, for instance powers of a principal unit of infinite
		order with exponents $2i-n-1$. Subtract a coboundary to make $f(a_0)$
		diagonal. Commutativity with $a_0$ makes $f(A)$ diagonal. Thus in
		positive characteristic $f(d)=0$ for $d\in\mathcal P$.
		
		\proofstep{2}{Restrict to one root subgroup}
		For $i\ne j$ write $u_{ij}(x)=I+xE_{ij}$. We call
		$\{u_{ij}(x):x\in\mathfrak m\}$ the corresponding root subgroup.
		Fix $i,j$ and set $u(x)=u_{ij}(x)$, $Y(x)=f(u(x))$ for $x\in\mathfrak m$.
		For $a\in A$ with $\lambda=a_{ii}/a_{jj}$ we have
		\begin{equation}\label{eq:diag-covariance}
			Y(\lambda x)=\Ad(a)Y(x)+
			\lambda x\bigl(f(a)_{ii}-f(a)_{jj}\bigr)E_{ij}.
		\end{equation}
		Taking $\lambda=1$ leaves only the $ij$ and $ji$ entries off the
		diagonal. Indeed, for each $l\ne i,j$ we may use the entries
		$v,v,v^{-2}$ at $i,j,l$ and $1$ elsewhere, with $v$ a principal
		unit of infinite order.
		
		Fix $x\ne0$ and put $D=Y(x)_{ii}-Y(x)_{jj}$, $B=Y(x)_{ji}$.
		Commutativity of $u(x)$ and $u(\lambda x)$ gives
		\[
		(\Ad(u(x))-1)Y(\lambda x)=(\Ad(u(\lambda x))-1)Y(x).
		\]
		The $ij$ entry of $(\Ad(u(x))-1)X$ is
		$x(X_{jj}-X_{ii})-x^2 X_{ji}$. Thus \eqref{eq:diag-covariance}
		gives
		\[
		(1-\lambda)D+x(\lambda^{-1}-\lambda^2)B=0 .
		\]
		This holds for infinitely many $\lambda$, so $D=B=0$ in every
		characteristic. Thus $Y(x)$ commutes with the whole root subgroup,
		and $Y$ is additive. The diagonal part of $Y$ is unchanged under scaling
		by $\lambda$, so vanishes on $(\lambda-1)\mathfrak m$. Choosing one ratio $\lambda\ne1$ for
		each pair $i,j$, take $r$ large enough that $\mathfrak m^r$ lies
		in all these ideals. Write $Y(x)=L(x)E_{ij}$ on $\mathfrak m^r$.
		
		\proofstep{3}{Prove that $L$ is $F$-linear}
		In characteristic zero continuity and additivity make $L$ linear
		over $\Zp$. In positive characteristic take $a=d_i$ in
		\eqref{eq:diag-covariance}. We have $f(d_i)=0$ and $\lambda=1+t$.
		Subtracting $L(x)$ gives $L(tx)=tL(x)$, so continuity makes $L$
		linear over $\Fp[[t]]$.
		Hence $L$ extends by localization to a linear endomorphism of $F$
		over $F_0=\Qp$ or $\Fp((t))$, respectively.
		
		We need just one diagonal ratio $\lambda$ generating $F$ over
		$F_0$. Choose a primitive element $z$ of the finite separable
		extension $F/F_0$. For $u\in F_0$ sufficiently small,
		$v=1+uz$ is a principal unit and $\lambda=v^2$ is the ratio
		obtained by putting $v,v^{-1}$ in positions $i,j$. Distinct
		embeddings of $F$ over $F_0$ give distinct polynomials
		$(1+u z)^2$ in $u$, even in characteristic two. Excluding
		finitely many values of $u$ therefore gives $F=F_0(\lambda)$.
		
		Let $m_\lambda$ denote multiplication by $\lambda$ on $F$.
		By \eqref{eq:diag-covariance} the commutator
		$L m_\lambda-m_\lambda L$ is multiplication by
		$\lambda(f(a)_{ii}-f(a)_{jj})$, where $a$ is the diagonal
		matrix just chosen. The identity extends from $\mathfrak m^r$
		to $F$ by $F_0$-linearity.
		After extending scalars to a splitting field, $m_\lambda$ has
		distinct eigenvalues. In an eigenbasis every multiplication
		operator is diagonal, whereas the commutator with a diagonal
		matrix has zero diagonal. Hence $L m_\lambda=m_\lambda L$.
		Since $\lambda$ generates $F$ over $F_0$, we obtain
		$L(x)=c_{ij}x$. Returning to \eqref{eq:diag-covariance} for
		every $i\ne j$ now gives $f(A)=0$.
		
		\proofstep{4}{Identify a single coboundary}
		The map sending $g$ to the projective class of
		$(I+\varepsilon f(g))g$ over $F[\varepsilon]/(\varepsilon^2)$
		is a homomorphism by the cocycle identity. A change of representative
		of $f(g)$ only multiplies the matrix by a scalar unit. The homomorphism fixes $A$
		and rescales each $x\in\mathfrak m^r$ in the $ij$ root subgroup by $1+\varepsilon c_{ij}$.
		For distinct indices the elementary commutator relation gives
		$c_{il}=c_{ij}+c_{jl}$. For opposite roots use the factorization
		\[
		u_{ij}(x)u_{ji}(y)
		=u_{ji}(y/s)\diag_{ij}(s,s^{-1})u_{ij}(x/s),\quad s=1+xy,
		\]
		for nonzero $x,y\in\mathfrak m^r$. The diagonal matrix here has
		entries $s,s^{-1}$ at $i,j$ and $1$ elsewhere. The transformed representatives
		have the same invertible $ij$ entry, hence are equal. The $ii$ entry
		gives $c_{ij}+c_{ji}=0$. Thus $c_{ij}=b_j-b_i$, and subtracting
		the coboundary of $\diag(b_i)$ kills $f$ on $U_r$ by
		Gaussian elimination. For every $l\ge1$, a class fixed by $U_l$ is diagonal by
		conjugation with a diagonal element of $U_l$ with distinct entries,
		and then scalar by conjugation with the root subgroups of depth $l$.
		Normality of $U_r$ forces the adjusted cocycle to take values in
		these invariants.
	\end{proof}
	
	\subsection{Uniformity in the length}
	
	\begin{lemma}\label{lem:bounded-linear}
		Let $A$ be a complete discrete valuation ring with finite residue
		field, fraction field $F$ and uniformizer $\varpi$. Let $H$ be a
		topologically finitely generated profinite group acting continuously
		on a finite free $A$-module $V$. Put $V_j=V/\varpi^j V$ and
		$V_F=V\otimes_A F$.
		\begin{enumerate}
			\item Fix a set $\mathcal T\subseteq H\times\Hom_A(V,A)$.
			Suppose every coboundary with values in $V$ satisfies
			\[
			\lambda(f(g))=0\quad((g,\lambda)\in\mathcal T)
			\]
			and every cocycle with values in $V_F$ satisfying these equations
			is a coboundary. Then there is an integer $b\ge0$ such that for each
			$j\ge1$ and each $f\in Z^1(H,V_j)$ satisfying the equations
			modulo $\varpi^j$, one has $\varpi^b[f]=0$ in $H^1(H,V_j)$.
			\item Let $U\subseteq H$ be a subgroup with $V_F^U=0$. Then there
			is an integer $c\ge0$ such that $\varpi^cV_j^U=0$ for every $j\ge1$.
			The length of $V_j^U$ over $A$ is constant for $j$ sufficiently large.
		\end{enumerate}
	\end{lemma}
	
	\begin{proof}
		Choose a free profinite presentation on $m$ generators. Arbitrary
		values on these generators define a unique continuous cocycle on
		the free group, by the universal property applied to $V\rtimes H$.
		This construction is linear and commutes with reduction, and extends
		to $F$ by clearing denominators. Descent requires vanishing on the
		relators. These equations and the given conditions are rows on
		$V^m$ over $A$. Their span is finitely generated, so at every
		precision the classes in question are the middle cohomology of
		one complex of finite free modules
		\[
		V\xrightarrow{\partial}V^m\xrightarrow{D}A^r
		\]
		reduced to that precision. Here $\partial$ gives the coboundaries.
		Exactness in the middle over $F$ gives a splitting. Take a complement of
		$\ker D$ and invert the restriction of $D$ to this complement
		on $\im D$. Lift $\ker D$ along $\partial$.
		Clearing denominators gives integral matrices $P,Q$ with
		$\varpi^b I=\partial P+QD$ for some $b$. Reduction proves the first
		assertion. For the second, the rows of $u-1$ for all $u\in U$
		again span a finitely generated module. The matrix of generators
		is injective over $F$. If the elementary divisors of this matrix are
		$\varpi^{b_i}$ then $V_j^U\simeq\bigoplus_i A/\varpi^{\min(j,b_i)}$,
		by Smith normal form.
	\end{proof}
	
	\begin{lemma}\label{lem:diag-integral}
		Let $R=k[[t]]$ and $H=\overline{\langle U_1,d_1\rangle}$.
		Then there exist integers $b_0,c\ge0$, depending only on $n,p,k$,
		such that for every $l\ge1$,
		\[
		t^{b_0}[f]=0\ \text{in }H^1(H,\mathcal C_l)
		\quad\text{and}\quad t^c\mathcal C_l^{U_1}=0
		\]
		for every $f\in Z^1(H,\mathcal C_l)$ passing the diagonal tests.
	\end{lemma}
	
	\begin{proof}
		Let $B$ be the closed subgroup generated by $d_1$ and lifts of
		an $\Fp$-basis of $U_1/U_2$. Since $d_id_1^{-1}\in U_1$, the
		terms of degree one of $B$ include those of all $d_i$.
		Lemma~\ref{lem:graded} applied to $B\cap U_1$ as a subgroup
		normalized by $B$ gives $B\cap U_1=U_1$. Thus $B=H$ and $H$ is
		topologically finitely generated. Apply Lemma~\ref{lem:bounded-linear}
		to $\mathcal C$, taking for the equations the diagonal differences
		at the $d_i$ and for $U$ the group $U_1$. The hypotheses over
		$F$ follow from Lemma~\ref{lem:diag-rational}.
	\end{proof}
	
	\subsection{Passage to the finite joint image}
	
	Choose a power $w\ge2$ of $p$ with $w-1\ge b_0+c$. We now take $h=3w$
	in Section~\ref{sec:bootstrap} and then choose the cyclotomic
	level $r$ as there. In particular $e>h$. Fix integers $m\ge h$ and $L\ge2e$. Let
	$P_m:G_K\to\GL_n(\OO/\pi^m)$ be a continuous lift of $\rhobar$
	with determinant $\delta\bmod\pi^m$. Put
	\[
	J_m=\im(P_m,\delta,\epsilon_p\bmod\pi^L).
	\]
	In particular we retain the full character $\delta$, even if
	reduction modulo $\pi^m$ lowers the order of $\delta$. We refer to the last
	two coordinates as the determinant and cyclotomic coordinates.
	
	Assume the following local conditions.
	\begin{enumerate}
		\item At every marked prime $q$,
		$P_m(\tau_q)\equiv P_h(\tau_q)\bmod\pi^2$.
		\item At each marked diagonal prime $q$ of type $i$, the pair
		$P_m(\tau_q),P_m(\phi_q)$ is the reduction of an integral local
		lift of determinant $\delta$ in which $\tau_q$ acts by
		$I+\pi E_{ii}$ and $\phi_q$ acts diagonally, in a basis obtained
		by a change of basis congruent to $I$ modulo $\pi$.
	\end{enumerate}
	In $J_m$ write
	\[
	\Gamma(l)=\{(A,1,1):A\in\SL_n(\OO/\pi^m),\
	A\equiv I\bmod\pi^l\}.
	\]
	Lemma~\ref{lem:marked} shows that all these triples occur.
	Let $H_m$ be the subgroup generated by $\Gamma(1)$ and the
	diagonal inertia elements with their determinant coordinates.
	The latter determinants generate $\langle\zeta_{p^r}\rangle$.
	Thus $H_m$ consists of precisely the triples with trivial residual
	and cyclotomic coordinates and determinant in this cyclic group.
	In particular $H_m$ is normal in $J_m$.
	
	For $1\le l\le w$ let $T_l=\mathfrak{sl}_n(\OO/\pi^l)$ with
	the conjugation action of $P_m$ and write $D_l=T_l^D$. The identification
	$t\mapsto\pi$ and the choice of $\xi_p$ identify $D_l$
	with $\mathcal C_l(1)$ via the pairing
	\begin{equation}\label{eq:top-trace}
		(X,Y)\longmapsto
		\Tr_{k/\Fp}\bigl([t^{l-1}]\tr(XY)\bigr).
	\end{equation}
	Here $[t^i]$ denotes the coefficient of $t^i$. This pairing
	is perfect by the trace duality over $R$ and the nondegeneracy
	of the field trace. The twist is trivial on $H_m$. Reduction
	on the $\mathcal C_l$ corresponds to the transpose of inclusion
	by multiplication by a power of $\pi$ on the $T_l$.
	
	At a marked diagonal prime $q$, let $Z_q\subseteq H^1(G_q,T_w)$
	be the image of the unramified cocycles whose value on $\phi_q$
	is diagonal of trace zero in the indicated basis.
	We may multiply Frobenius on the left by a
	diagonal matrix of determinant one congruent to $I$ modulo
	$\pi^a$, where $a=m-w+1$. This preserves the tame relation.
	Modulo $\pi^{m+1}$ the resulting variations are unramified
	cocycles with arbitrary trace-zero diagonal Frobenius value in
	$T_w$. Indeed the diagonals commute with the local image, and
	one can solve for the last entry of the multiplier by the
	determinant since $2a\ge m+1$.
	
	\begin{proposition}\label{prop:diagonal}
		Let $w\ge2$ be a power of $p$ with $w-1\ge b_0+c$. Take
		$h=3w$, $m\ge h$, $L\ge2e$, and suppose that $P_m$ satisfies
		the two local conditions above. Put
		$J_m=\im(P_m,\delta,\epsilon_p\bmod\pi^L)$.
		Suppose that $\eta\in H^1(J_m,D_w)$ satisfies
		\[
		\inv_q(z\cup\res_q(\operatorname{inf}\eta))=0
		\qquad\text{for every marked diagonal prime }q
		\text{ and every }z\in Z_q .
		\]
		Then $\pi^{w-1}\eta=0$ in $H^1(J_m,D_w)$.
	\end{proposition}
	
	\begin{proof}
		We first show that the restriction to $H_m$ can be studied
		over $k[[t]]$, independently of $m$. We then translate the
		local orthogonality hypothesis into the diagonal tests.
		
		\proofstep{1}{Reduce the matrix precision to $w+1$}
		Let $f$ represent $\eta$. We claim that $f$ vanishes on
		$\Gamma(w+1)$. We prove by induction on $1\le l\le w$ that
		$f_l=f\bmod t^l$ vanishes on $\Gamma(l+1)$.
		The values on $\Gamma(l)$ lie in $t^{l-1}D_l$ by the
		preceding step, vacuously for $l=1$. The last layer is fixed by $H_m$,
		and $\Gamma(l)$ acts trivially on $D_l$. For $x\in H_m$ and
		$y\in\Gamma(l)$ we therefore have
		\[
		f_l(xyx^{-1})=x f_l(y)+(1-xyx^{-1})f_l(x)=f_l(y).
		\]
		Thus $f_l$ kills $[H_m,\Gamma(l)]=\Gamma(l+1)$, by
		Lemma~\ref{lem:graded} applied to the matrix projection of $H_m$.
		Indeed, the other two coordinates of any commutator are trivial.
		
		\proofstep{2}{Retain the full determinant}
		The reduced matrix need not determine the value of $\delta$.
		More precisely, $H_m/\Gamma(w+1)$ consists of the triples
		\[
		(B,\zeta_{p^r}^z,1),\quad B\in\GL_n(\OO/\pi^{w+1}),\quad
		B\equiv I\bmod\pi,\quad \det B=\zeta_{p^r}^z\bmod\pi^{w+1}.
		\]
		Map $H$ to this group by reducing the matrix modulo $t^{w+1}$,
		sending $t$ to $\pi$, and sending the determinant $(1+t)^z$
		to $\zeta_{p^r}^z$. The exponent $z\in\Zp$ is unique since $1+t$
		has infinite pro-$p$ order. The two coordinates are compatible since
		$p^r>w+1$. This map is onto. Divide by the image of $d_1^z$ and
		lift the remaining special linear matrix to $U_1$ by correcting
		one row.
		
		\proofstep{3}{Translate the local pairings into diagonal tests}
		At a marked diagonal prime let $d\in\mathcal P$ be the associated
		matrix over $R$. In the chosen local basis the inertia generator
		maps to the reduction of $d$ in the quotient above. Indeed,
		the character $\theta_1$ takes the value $1$ on the chosen inertia
		generator by Proposition~\ref{prop:many-variables}. To justify
		the change of basis, let $P\equiv I\bmod\pi$ conjugate
		the prescribed diagonal pair to the given pair. Multiplying $P$
		on the right by a diagonal matrix commuting with the pair makes
		$\det P=1$, so $(P,1,1)\in\Gamma(1)$ at matrix precision $m$.
		Writing $x$ for this triple and $y$ for the element with
		diagonal inertia in the standard basis, we have
		\[
		x^{-1}f(xyx^{-1})=f(y)+(1-y)x^{-1}f(x).
		\]
		The second term has zero diagonal part, so the test in the
		chosen local basis is exactly the test at $y$.
		
		By \eqref{eq:fixed-frobenius-pairing} the pairing with a Frobenius
		variation is evaluation against the value on tame inertia.
		The annihilator of all trace-zero diagonal matrices under
		\eqref{eq:top-trace} consists of the classes with equal diagonal
		entries. Indeed, pairing with all multiples of $E_{ii}-E_{jj}$
		tests the difference of the $i$th and $j$th diagonal entries by a perfect pairing on
		$k[t]/(t^w)$. Thus the pullback to $H$ passes the diagonal tests.
		
		Lemma~\ref{lem:diag-integral} kills the pullback class by
		$\pi^{b_0}$. Both inflations, from $H_m/\Gamma(w+1)$ to $H$
		and to $H_m$, are injective in degree one. Thus
		$\pi^{b_0}\eta$ restricts to zero on $H_m$, and so comes from
		$H^1(J_m/H_m,D_w^{H_m})$. The same lemma kills $D_w^{H_m}$
		by $\pi^c$, since the image of $U_1$ acts by the corresponding
		special linear matrices. Now $b_0+c\le w-1$ gives the conclusion.
	\end{proof}
	
	\section{Finite approximations in mixed characteristic}\label{sec:mixed}
	
	We keep the integer $w$, the height $h=3w$, the coefficient ring
	and the determinant just chosen. The identity $p=0$ in
	$\OO/\pi^w$ remains available even when we seek a lift far beyond
	height $e$. Only the \emph{kernel} of the step needs to have exponent
	$p$.
	
	\subsection{Frobenius matrices and norms}
	We want to allow inertia of the form $I+yE_{12}$ at a new
	prime of norm $Q$. For a diagonal Frobenius matrix, the condition
	$x_1/x_2=Q$ guarantees the tame relation for every $y$. In Section~\ref{sec:tame-families} we
	will also need the eigenvalues to remain distinct as $Q$ varies.
	Both requirements can be met by taking the eigenvalues in
	geometric progression.
	
	Let $R_0\ge1$ be a prescribed length for local conditions. Write
	$e=v_\pi(p)$. Choose $s$ divisible by $e$ and sufficiently large that
	\begin{equation}\label{eq:norm-target}
		s\ge\max(4e,R_0+e),\qquad
		Q_0=1+p^{s/e}\in\epsilon_p(\ker(\rhobar,\delta)).
	\end{equation}
	This is possible by Lemma~\ref{lem:cyclotomic-open} since
	$\ker(\rhobar,\delta)$ is open in $G_K$.
	We use $Q_0$ only to prescribe congruences on the norms of
	auxiliary primes. In particular, over a function field we need
	$\mathrm Nq=q_0^{\deg q}$ to approximate $Q_0$ in $\Zp^\times$.
	
	\begin{lemma}\label{lem:regular-frobenius}
		Suppose $n\ge2$ and fix $s,Q_0$ as in \eqref{eq:norm-target}.
		Let $Q\in\Zp^\times$ satisfy $v_\pi(Q-Q_0)>s$. Write $b$ for
		the square root of $Q$ in $1+p\Zp$ if $p$ is odd and in
		$1+4\Z_2$ if $p=2$. Put
		\[
		t_Q=\diag(b^{n-1},b^{n-3},\ldots,b^{1-n})
		=\diag(x_1,\ldots,x_n).
		\]
		Then $t_Q\in\SL_n(\OO)$, and for $i<j$ we have
		\begin{equation}\label{eq:tame}
			x_1/x_2=Q,\qquad v_\pi(x_i-x_j)=s+v_\pi(j-i).
		\end{equation}
		For every integer $L>s$ with $Q\equiv Q_0\bmod\pi^L$ we also have
		\begin{equation}\label{eq:tame-precision}
			t_Q\equiv I\bmod\pi^{s-e},\qquad
			t_Q\equiv t_{Q_0}\bmod\pi^{L-e}.
		\end{equation}
	\end{lemma}
	
	\begin{proof}
		Since $v_\pi(Q-1)=s\ge4e$, Hensel's lemma gives the indicated
		square root. The exponents sum to zero and $x_i/x_j=Q^{j-i}$.
		For every positive integer $d$ we have
		\[
		v_\pi(Q^d-1)=s+v_\pi(d).
		\]
		Indeed, for $X\in 1+p^4\Zp$ with $X\ne1$, raising $X$ to
		a power prime to $p$ preserves $v_\pi(X-1)$, while raising $X$
		to the $p$th power increases this valuation by $e$. Both
		assertions follow by expanding in powers of $X-1$. This proves
		\eqref{eq:tame}. If $b_0$ is the corresponding root of $Q_0$,
		then $b+1$ and $b+b_0$ both have valuation $v_\pi(2)\le e$.
		Factoring $Q-1$ and $Q-Q_0$ gives \eqref{eq:tame-precision}.
	\end{proof}
	
	\subsection{One step at an arbitrary height}
	
	\begin{lemma}\label{lem:mixed-step}
		Keep $w,h,\OO,\delta$ as in Section~\ref{sec:diagonal} and
		$s,Q_0$ as in \eqref{eq:norm-target}. Choose the matrices $t_Q$
		of Lemma~\ref{lem:regular-frobenius}. Let $m\ge h$ and put
		$a=m-w+1$. Let $S$ be a finite admissible set for $\rhobar,\delta$
		containing $S_0$ and the marked primes. Suppose that
		$P_m:G_{K,S}\to\GL_n(\OO/\pi^m)$ is a continuous lift of
		$\rhobar$ with determinant $\delta\bmod\pi^m$. For each $v\in S$
		fix an integral lift $\sigma_v$ of $P_m|_{G_v}$ of determinant
		$\delta$. Assume the two conditions of
		Proposition~\ref{prop:diagonal} at the marked primes, using
		these $\sigma_v$.
		
		Then there exist a finite set $S'\supseteq S$, a continuous lift
		$P_{m+1}:G_{K,S'}\to\GL_n(\OO/\pi^{m+1})$ of $\rhobar$ and
		integral lifts $\sigma'_v$ of $P_{m+1}|_{G_v}$ for all $v\in S'$
		such that
		\begin{enumerate}
			\item $\det\sigma'_v=\delta|_{G_v}$,
			$\det P_{m+1}=\delta\bmod\pi^{m+1}$ and
			$P_{m+1}\equiv P_m\bmod\pi^a$.
			\item At $v\in S$, $\sigma'_v$ is obtained from $\sigma_v$ by
			conjugation by a matrix congruent to $I$ modulo $\pi^a$.
			At a marked diagonal prime one may first multiply Frobenius,
			in the indicated basis, by a diagonal matrix of determinant one
			congruent to $I$ modulo $\pi^a$, leaving inertia unchanged.
			\item Each $q\in S'\setminus S$ splits completely in the field
			cut out by $(\rhobar,\delta)$. Writing $Q=\mathrm Nq$, one has
			$v_\pi(Q-Q_0)>s$. In a suitable integral basis $\sigma'_q$ is
			tame and satisfies
			\[
			\sigma'_q(\phi_q)=t_Q,\qquad
			\sigma'_q(\tau_q)=I+yE_{12},\qquad a\le v_\pi(y)\le m.
			\]
		\end{enumerate}
	\end{lemma}
	
	\begin{proof}
		We use the diagonal primes to deal with classes inflated from
		$J_m$. We then add temporary primes and move the ramification
		so that the new local representations lift to characteristic zero.
		
		\proofstep{1}{Vary Frobenius at the diagonal primes}
		Choose the cyclotomic precision of $J_m$ to be
		$L\ge\max(m+1+e,s+1,3e)$. Choose bases at the old primes
		so that $\sigma_v\bmod\pi^m=P_m|_{G_v}$.
		For the step from $P_m\bmod\pi^a$ to height $m+1$, the error in
		$H_c^2(G_{K,S},T_w)$ is $\pi^{w-1}O_w$ by Lemma~\ref{lem:window}.
		By Proposition~\ref{prop:diagonal} every class from $H^1(J_m,D_w)$
		orthogonal to the allowed diagonal Frobenius changes is killed by
		$\pi^{w-1}$. Hence the error pairs to zero with every such class.
		Let $U$ be the direct sum of the spaces of these variations and
		put $B=H^1(J_m,D_w)$. By compatibility of the boundary map with
		localization, changing the targets adds to the error functional
		on $B$ an element of the image of $U\to B^\vee$, with
		$\vee$ denoting the $\Fp$-dual. This image is exactly the
		annihilator of $\ker(B\to U^\vee)$. We can therefore choose the
		variations to make the resulting error orthogonal to all classes
		inflated from $J_m$. Each new target still agrees with the base
		representation modulo $\pi^a$.
		
		\proofstep{2}{Prescribe inertia at temporary primes}
		The kernel for the step from precision $a$ to $m+1$ identifies
		with $T_w$ by $X\mapsto I+\pi^a X$, since $a+w=m+1$ and
		$2a\ge m+1$. Under $\OO/\pi^w\simeq k[t]/(t^w)$ the
		kernel is killed by $p$ and spanned over $\Fp$ by
		\[
		t^j N,\qquad 0\le j<w,\quad N\in\mathcal N.
		\]
		For each $N$ use an integral basis lifting a basis in which
		$N=E_{12}$. In this basis prescribe $t_{Q_0}\bmod\pi^m$ for the
		matrix in $J_m$, together with determinant one and cyclotomic
		coordinate $Q_0$. First choose the external coordinates using
		\eqref{eq:norm-target}, then adjust the matrix by the full
		congruence image. Let $L_0$ be the field cut out by
		$P_m\bmod\pi^w$ and $\mu_p$, including also $\mu_4$ if $p=2$.
		The field $L_0$ trivializes $T_w$ and $D_w$. By
		\eqref{eq:tame-precision} and $s-e\ge w$ the prescribed
		element is in the image of $G_{L_0}$.
		
		Apply Lemma~\ref{lem:inertia} to the pullback along $J_m$
		of the lifting problem from height $a$ to height $m+1$, with
		the determinant prescribed by the determinant coordinate. The
		base matrix in this pullback is the reduction of $P_m$ modulo
		$\pi^a$. Thus the resulting representation $P$ at height $m+1$
		agrees with $P_m$ through height $a$, and we may change the
		coefficients of degrees $a,\ldots,m-1$. At the old primes $P$
		agrees with the chosen local lifts up to conjugacy. At each
		temporary prime $P$ has inertia $I\pm\pi^{a+j}E_{12}$ in the
		given basis, and the Frobenius matrix agrees with $t_{Q_0}$ modulo $\pi^a$. The latter agreement
		alone need not give an integral local lift.
		
		\proofstep{3}{Express the Frobenius errors as commutators}
		Use $\Gamma(l)$ now for the determinant-one congruence subgroup
		of depth $l$ at matrix precision $m+1$, with trivial external
		coordinates in the joint image of $P,\delta,\epsilon_p\bmod\pi^L$.
		Lemma~\ref{lem:marked} still applies, since $a\ge2$. Let $D_i$ denote the triple
		given by the marked inertia with diagonal entry $\zeta_{p^r}$
		at $i$. The matrix of $D_i^w$ satisfies
		\[
		D_i^w\equiv I+\pi^w E_{ii}\pmod{\pi^{w+1}}
		\qquad\text{in the matrix coordinate}.
		\]
		Indeed $w$ is a power of $p$, $e>w$, and the change of basis is
		the identity modulo $\pi$. The cyclotomic coordinate is trivial.
		The determinant of $D_i^w$ need not be trivial, which is why $L_0$ was
		defined using only the matrix modulo $\pi^w$ and roots of unity.
		
		Let $B$ be the subgroup generated by $\Gamma(w)$ and all $D_i^w$.
		Since $P$ and $P_m$ agree modulo $\pi^w$, we have
		$B\subseteq\im G_{L_0}$. We claim that
		\begin{equation}\label{eq:commutator}
			\Gamma(a)\subseteq[B,B]
			\subseteq\im\bigl([G_{L_0},G_{L_0}]\bigr).
		\end{equation}
		Indeed, the matrix projection of $B$ satisfies the hypotheses
		of Lemma~\ref{lem:graded} with $r=w$, and the other coordinates
		are abelian. Hence $[B,\Gamma(w)]=\Gamma(2w)$, which contains
		$\Gamma(a)$ since $m\ge3w$.
		
		At a temporary prime $q$ the triple with matrix
		$P(\phi_q)^{-1}t_{Q_0}$ and trivial external coordinates belongs to
		$\Gamma(a)$, since both matrices have determinant one and agree
		modulo $\pi^a$. By \eqref{eq:commutator} choose $\Delta$ in
		Lemma~\ref{lem:move} with
		$P(\phi_q\Delta)=t_{Q_0}\bmod\pi^{m+1}$ and with the cyclotomic
		coordinate unchanged. Apply the lemma with $F$ recording the
		current lift and $J_m$. Do this one temporary prime at a time.
		At the other temporary primes the decomposition groups act trivially on $T_w$.
		A local coboundary thus vanishes there, so the prescribed inertia
		and the Frobenius congruence persist. At each replacement prime
		the new cocycle has zero value on a suitable Frobenius lift, and
		the new representation takes the value $t_{Q_0}$ there modulo
		$\pi^{m+1}$. Once the representation is unramified at a temporary
		prime, remove that prime from the support and exclude the prime
		from subsequent choices.
		
		\proofstep{4}{Lift the new local representations}
		At a replacement prime we have $Q\equiv Q_0\bmod\pi^L$. By
		\eqref{eq:tame-precision} the new Frobenius lifts to $t_Q$,
		and the inertia lifts to $I+yE_{12}$ with $v_\pi(y)=a+j$.
		The new primes have trivial residual and determinant coordinates. Since
		\[
		t_Q E_{12}t_Q^{-1}=QE_{12},\qquad
		(I+yE_{12})^Q=I+QyE_{12},
		\]
		we obtain an integral representation of the tame quotient.
		Continuity follows by taking continuous powers of $t_Q$ on
		$\widehat\Z$ and of $I+yE_{12}$ on $\Zp$. At the old primes
		a conjugacy in the additive kernel lifts to a conjugacy by an
		integral matrix congruent to $I$ modulo $\pi^a$. In particular,
		at every marked diagonal prime the two matrices remain diagonal in a
		common basis, and the coefficients of $\pi$ in the inertia
		matrices remain unchanged.
	\end{proof}
	
	\section{Integral local conditions}\label{sec:uniform}
	
	Lemma~\ref{lem:mixed-step} gives lifts of arbitrarily large
	height over a fixed ring $\OO$. To stop adding primes, we must
	know in advance when a cohomological correction can be realized
	by changing an integral local lift.
	
	Suppose that two local lifts agree modulo $\pi^A$. If $A\ge r$,
	the difference modulo $\pi^{A+r}$ gives a cocycle with coefficients
	modulo $\pi^r$. We need a converse. Which cocycles can we realize
	in this way? A bound on $A$ for each individual prime would not
	suffice, since the set of primes may grow with the desired height.
	We will obtain one bound for all auxiliary primes before choosing
	the height in Proposition~\ref{prop:seed}.
	
	\subsection{Local tangent lattices}
	
	Put $T=\mathfrak{sl}_n(\OO)$, $T_r=T/\pi^rT$, $d=n^2-1$ and
	$E=\Frac\OO$. For a local lift $\sigma$ at $v$, the group $G_v$
	acts on $T$ by conjugation through $\sigma$.
	We use finite free lattices $Z\subset Z^1(K_v,T)$ containing
	the coboundaries. We require $Z$ to be \emph{saturated}. Thus
	for an integral cochain $z$, the condition $\pi z\in Z$ implies
	$z\in Z$.
	Thus $Z_r=Z/\pi^r Z$ embeds into $Z^1(K_v,T_r)$ and
	\begin{equation}\label{eq:uniform-z-exact}
		0\longrightarrow Z_i\xrightarrow{\pi^j} Z_{i+j}
		\longrightarrow Z_j\longrightarrow0.
	\end{equation}
	If $L_r$ is the image of $Z_r$ in cohomology, then
	\begin{equation}\label{eq:local-length}
		\ell L_r=r(\rank Z-d)+\ell H^0(K_v,T_r),
	\end{equation}
	since every coboundary modulo $\pi^r$ lifts to a coboundary.
	Here $H^0$ denotes ordinary invariants at every prime.
	
	Fix $R\ge1$. We say that the local conditions in a family of
	lifts of fixed determinant are \emph{constant modulo $\pi^R$} if
	the actions on $T_r$ and the submodules $Z_r$ are independent
	of the member for $r\le R$. We say that \emph{corrections are
		possible from depth $a_0$}, where $a_0\ge R$, if for each member $\sigma$, $A\ge a_0$, $r\le R$
	and $z\in Z_r$ there is a member $\sigma'$ with
	\begin{equation}\label{eq:family}
		\sigma'(g)\sigma(g)^{-1}\equiv I+\pi^A z(g)
		\pmod{\pi^{A+r}}\qquad(g\in G_v).
	\end{equation}
	
	We call $\rank Z$ the rank of this family.
	For a tuple $F$ of generator matrices, the \emph{relative differential}
	in direction $u$ is $F'(x)u\,F(x)^{-1}$, evaluated component by
	component.
	
	\begin{lemma}\label{lem:analytic-ball}
		Fix $R\ge1$. Let $G$ be a quotient of $G_v$ with topological
		generators $g_1,\ldots,g_b$. Let $\sigma_x:G\to\GL_n(\OO)$
		be continuous representations of the same determinant for $x$
		in an open neighbourhood of $0$ in $E^t$. Suppose
		$F(x)=(\sigma_x(g_i))_{i=1}^b$ is analytic, the differential of $F$ at
		$0$ is injective, and, for each $x$ near $0$, the image of the
		relative differential $D(x)$ contains
		\[
		(B-\Ad(\sigma_x(g_i))B)_{i=1}^b
		\qquad(B\in\mathfrak{gl}_n(E)).
		\]
		Then on a ball about $0$ the representations admit saturated
		lattices $Z$ of rank $t$ containing all coboundaries. The local
		conditions are constant modulo $\pi^R$ and corrections are possible
		from some depth $a_0\ge R$.
		
		Suppose in addition that the tuples $F(x)$ depend on a parameter
		in a compact subset of $E^u$, extend jointly analytically to a
		neighbourhood of the centres, and satisfy these hypotheses for all
		parameters on a common neighbourhood of $x=0$. Then $a_0$ may be
		chosen independently of the parameter, even if the quotient varies
		with $b$ and $t$ fixed.
	\end{lemma}
	
	\begin{proof}
		We normalize the parameters once at the centre of the ball.
		On a small enough ball the same normalization works at every
		point.
		
		\proofstep{1}{Choose integral tangent coordinates}
		We have $D(x)u=F'(x)u\,F(x)^{-1}$ component by component. Choose linear
		coordinates so the columns of $D(0)$ are a basis of the intersection
		of $\im D(0)$ with the integral matrices. This intersection is a
		direct summand, so some maximal minor is a unit. On a small closed
		ball both $F(x)$ and $D(x)$ are constant modulo $\pi^R$ and the
		minor remains a unit. Uniformly for $x$ in this ball, $u\in\OO^t$
		and all sufficiently large $A$, translation by $\pi^A u$ stays
		in the ball and gives
		\[
		F(x+\pi^A u)F(x)^{-1}
		\equiv I+\pi^A D(x)u\pmod{\pi^{A+R}}.
		\]
		Indeed, the difference quotient extends continuously to increment
		zero with value $D(x)u$, by the convergent power series on a
		smaller ball. Compactness gives the uniform assertion.
		
		\proofstep{2}{Pass from generator values to cocycles}
		For any fixed precision $r$, the same calculation with $A$ large
		gives a cocycle modulo $\pi^r$ on the whole group. Agreement of
		the two representations modulo $\pi^A$ holds on generators and
		hence everywhere, and $2A\ge A+r$ makes their relative difference
		additive after division. The values on the generators determine the cocycle. Passing through all $r$ gives integral cocycles with
		generator values $D(x)u$. Their lattice is saturated by the unit
		minor and contains the coboundaries by hypothesis. The same argument
		at precision $R$ proves constancy modulo $\pi^R$ and \eqref{eq:family}.
		\proofstep{3}{Choose the depth uniformly}
		The coordinate change, the unit minor and the congruences
		persist in a neighbourhood of each additional parameter.
		A finite cover of the compact parameter set gives one bound.
		Only the generator matrices enter the estimate, so the relations
		of the quotient may vary with the parameters.
	\end{proof}
	
	\begin{lemma}\label{lem:local-systems}
		Fix a prime $v$ of $K$, an integer $R\ge1$ and an integral
		representation $\sigma:G_v\to\GL_n(\OO)$ lifting
		$\rhobar|_{G_v}$. If $K$ is a number field and $v\mid p$,
		assume that $\sigma$ is one of the smooth lifts chosen in
		Proposition~\ref{prop:local-coefficients}, possibly after extension
		of coefficients and integral conjugacy. Then $\sigma$ belongs
		to a family with determinant $\det\sigma$ whose local conditions
		are constant modulo $\pi^R$ and which admits corrections from
		some depth $a_0\ge R$. Integral conjugacy preserves the depth.
		
		If $v$ is finite and $\ell_v\ne p$, then the rank of the family
		is $d$. At a fixed such $v$ the depth can be chosen uniformly
		for lifts with fixed determinant and fixed restriction to inertia
		up to integral conjugacy. This case covers every prime of a
		function field.
		
		If $K$ is a number field, then at the remaining primes the rank is
		\[
		\begin{cases}
			(1+[K_v:\Qp])d & \text{if } v\mid p,\\
			2ab & \text{if } v\text{ is real},\\
			0 & \text{if } v\text{ is complex},
		\end{cases}
		\]
		where $a,b$ are the multiplicities of $1,-1$ on complex conjugation
		at a real prime.
	\end{lemma}
	
	\begin{proof}
		At a finite prime put $H=\ker(\rhobar|_{G_v})$. All integral lifts
		factor through $G_v/\ker(H\to H^{(p)})$, where $H^{(p)}$
		denotes the maximal pro-$p$ quotient of $H$. This quotient is topologically finitely generated
		by Kummer theory as in Section~\ref{sec:framed}. Indeed, if
		$F$ is the fixed field of $H$, then $H^1(H,\Fp)$ embeds in
		$F(\mu_p)^\times/F(\mu_p)^{\times p}$, which is finite.
		
		\proofstep{1}{Treat the additional primes of a number field}
		Suppose that $K$ is a number field. At $v\mid p$ use the
		analytic parameters of Theorem~\ref{thm:transverse}.
		These parameters are among the translated matrix entries on the
		generators, and small conjugations preserve the equations. At
		a real prime use the conjugacy orbit of the involution, parametrized
		by exponentials of a complement to the centralizer. The tangent
		space consists of the two off-diagonal blocks for the rational
		eigenspaces and has dimension $2ab$. At a complex prime take
		the constant family.
		
		\proofstep{2}{Fix inertia at a finite prime with $\ell_v\ne p$}
		For either type of global field, fix the restriction $\iota$
		to inertia and let $X$ be Frobenius.
		Let $\mathfrak c$ be the centralizer of $\iota$ in
		$\mathfrak{gl}_n(E)$. Put $\mathfrak c^0=\mathfrak c\cap\mathfrak{sl}_n(E)$
		and choose a complement $\mathfrak b$ to $\mathfrak c$ in
		$\mathfrak{gl}_n(E)$. Use the pairs
		\[
		\bigl(\exp(U)X,\iota\bigr)
		\quad\text{conjugated by }\exp(B),\qquad
		U\in\mathfrak c^0,\quad B\in \mathfrak b
		\]
		near zero. The determinant and the conjugation action of
		Frobenius on the image of inertia are preserved up to simultaneous
		conjugacy. Define the representations first on $G_v$. A Frobenius
		lift defines a section of $G_v\to\widehat\Z$, so the displayed pairs define
		continuous representations by taking continuous powers of the
		Frobenius matrix. On a sufficiently small ball all the
		representations reduce to $\rhobar|_{G_v}$, hence factor
		through the finitely generated quotient above. We may take Frobenius and finitely many inertia
		elements as generators of this quotient. Indeed, multiply each of
		a finite set of generators by a continuous power of Frobenius so that
		the product lies in the image of inertia.
		
		\proofstep{3}{Compute the rank and the uniform bound}
		The differential on inertia detects $B$, and then Frobenius
		detects $U$. The rank is $\dim \mathfrak b+\dim\mathfrak c^0=d$.
		All infinitesimal conjugations occur, since conjugation by
		$\mathfrak c$ fixes inertia and changes Frobenius by a relative
		vector in $\mathfrak c^0$. This remains true nearby by the inverse
		function theorem applied to the product of exponentials from
		$\mathfrak b$ and $\mathfrak c$, and to the exponential on the determinant-one
		centralizer. The possible $X$ form a compact set, being cut out in
		$\GL_n(\OO)$ by the determinant, residual and inertia relations.
		Apply Lemma~\ref{lem:analytic-ball} with $X$ as additional parameter.
	\end{proof}
	
	\subsection{A common family for the auxiliary primes}\label{sec:tame-families}
	
	Let $q$ be a finite prime with $\ell_q\ne p$ and put $Q=\mathrm Nq$. We use the tame
	quotient with pro-$p$ inertia. A Frobenius matrix $X$ and an
	inertia matrix $Y$ of pro-$p$ order must satisfy $XYX^{-1}=Y^Q$.
	We need one family in which inertia can become trivial. When
	$X=\diag(x_1,\ldots,x_n)$ with $x_1=Qx_2$, we take $Y=I+yE_{12}$.
	At $y=0$ the pair $(X,Y)$ is unramified. We still want
	to vary $y$. To retain rank $d$ we therefore impose one equation
	on the variations of $X$, namely the linearization of $x_1=Qx_2$.
	On trace-zero diagonal matrices this gives $C_{11}=C_{22}$.
	For $n=2$ the equation over $E$ reduces to $C_{11}=0$.
	We use the latter equation before reducing modulo $\pi^r$,
	so the resulting functional remains surjective even when $p=2$.
	
	Write $N=E_{12}$ and put
	\[
	\alpha(C)=
	\begin{cases}
		C_{11}-C_{22},&n\ge3,\\
		C_{11},&n=2
	\end{cases}
	\qquad(C\in T).
	\]
	We also write $\alpha$ for the induced functional on $T_r$.
	
	Put $c_n=\max_{1\le d'<n}v_\pi(d')$. The bound in
	\eqref{eq:tame} keeps the eigenvalues separated uniformly in $Q$.
	
	\begin{lemma}\label{lem:tame-family}
		Fix integers $s\ge R\ge1$. Suppose that
		\[
		X=\diag(x_1,\ldots,x_n)\in\SL_n(\OO),\qquad x_1=Qx_2,
		\]
		and that $s\le v_\pi(x_i-x_j)\le s+c_n$ for every $i\ne j$.
		Then for every $y\in\pi\OO$ the pair $(X,I+yN)$ belongs to a
		family of determinant one and rank $d$ with constant local
		conditions modulo $\pi^R$. Corrections are possible from a depth
		$a_{\rm aux}(R,s)$ independent of $q,X,y$. If $y=0$, then the action
		on $T_r$ is trivial for $1\le r\le R$, and in coordinates given by
		evaluation on Frobenius and inertia the local lattice reduces to
		\begin{equation}\label{eq:tame-condition}
			Z_r=\ker(\alpha:T_r\to\OO/\pi^r)\oplus(\OO/\pi^r)N .
		\end{equation}
	\end{lemma}
	
	\begin{proof}
		Conjugate the pairs
		\[
		\bigl(\exp(C)X,\ I+(y+b)N\bigr)
		\]
		by $\exp(B)$, where $B$ is off-diagonal, $C$ is traceless diagonal
		with $C_{11}=C_{22}$, and $b\in E$, all near zero. The tame
		relation and determinant are preserved. Distinct eigenvalues make
		the differential on Frobenius injective in $B,C$, and the inertia
		coordinate detects $b$. The rank is $n(n-1)+(n-2)+1=d$.
		Small conjugations are allowed since every matrix near the identity
		is a product of an exponential from the off-diagonal space and a
		diagonal matrix, and diagonal conjugation merely rescales $y+b$.
		The triples $(Q,X,y)$ lie in a compact set. Indeed, the lower
		and upper bounds on $v_\pi(x_i-x_j)$ define closed conditions
		in $\Zp^\times\times(\OO^\times)^n\times\pi\OO$, and the upper
		bound excludes repeated eigenvalues even at a limit point.
		The formulas are analytic and the differential has the same
		rank throughout. Lemma~\ref{lem:analytic-ball} gives one depth
		bound for the whole family.
		
		If $y=0$, then $X$ is scalar modulo $\pi^s$, so $T_r$ is
		trivial for $r\le R$. The rational tangent on Frobenius consists
		of all off-diagonal matrices and the trace-zero diagonal matrices
		with first two entries equal. In dimension two the latter space is
		zero. Thus the Frobenius space is $\ker\alpha$ over $E$, and the
		inertia space is the independent line $EN$. The functional $\alpha$
		is split surjective over $\OO$, by $E_{11}-E_{33}$ for $n\ge3$
		and $E_{11}-E_{22}$ for $n=2$. Intersecting with integral matrices
		and reducing gives \eqref{eq:tame-condition}.
	\end{proof}
	
	\subsection{A bound independent of the final height}
	
	We first fix the coefficient ring and the determinant. We can
	then prescribe the precision to which the local conditions must
	remain constant, before choosing the height of the global lift.
	
	\begin{proposition}\label{prop:seed}
		Let $n\ge2$ and let $\rhobar:G_K\to\GL_n(k_0)$ be continuous.
		Then there exist a finite extension $k/k_0$, an integer
		$r\ge3$ and a continuous finite-order lift
		$\delta:G_K\to\OO^\times$ of $\det\rhobar$, where
		$\OO=W(k)[\zeta_{p^r}]$, $\pi=\zeta_{p^r}-1$ and $e=v_\pi(p)$,
		with the following property.
		
		For every $R_0\ge1$ and every positive multiple $s$ of $e$
		satisfying \eqref{eq:norm-target}, there exists
		$a_0\ge\max\{R_0,a_{\rm aux}(R_0,s)\}$ such that for every
		sufficiently large $N$ there are a finite admissible set $S$
		for $\rhobar,\delta$ and a continuous lift
		$P_N:G_{K,S}\to\GL_n(\OO/\pi^N)$ of $\rhobar\otimes_{k_0}k$
		satisfying
		\begin{enumerate}
			\item $\det P_N=\delta\bmod\pi^N$ and
			$P_N(\ker(\rhobar,\delta,\epsilon_p))=\Gamma_1(\OO/\pi^N)$.
			\item For each $v\in S$, $P_N|_{G_v}$ is the reduction of an
			integral lift of determinant $\delta|_{G_v}$ in a family with
			constant local conditions modulo $\pi^{R_0}$ admitting corrections
			from depth $a_0$. The saturated lattices contain all coboundaries
			and have the ranks of Lemma~\ref{lem:local-systems}.
		\end{enumerate}
	\end{proposition}
	
	\begin{proof}
		Choose $w$ as in Section~\ref{sec:diagonal}, take $h=3w$ and
		specialize as in Section~\ref{sec:bootstrap}. Keep this ring,
		determinant and the specified inertia matrices. For the chosen $s$ iterate
		Lemma~\ref{lem:mixed-step}. Consider the finitely many primes
		used to construct $P_h$. At every finite $v$ with $\ell_v\ne p$,
		inertia is fixed up to integral conjugacy, even where diagonal
		Frobenius varies. For a number field the targets at the infinite
		primes and the primes above $p$ vary only by integral conjugacy.
		Lemma~\ref{lem:local-systems} therefore gives one bound for
		this finite set.
		
		By \eqref{eq:tame}, the Frobenius eigenvalues at every later
		prime satisfy $s\le v_\pi(x_i-x_j)\le s+c_n$ for $i\ne j$.
		Lemma~\ref{lem:tame-family} gives the same bound
		$a_{\rm aux}(R_0,s)$ at all these primes, independently of the
		valuation of the inertia parameter.
		The same bound applies to the unramified pairs $(t_Q,I)$
		needed below. Take $a_0$ to be the maximum of these bounds and
		$R_0$. Lemma~\ref{lem:marked} gives the asserted congruence image.
	\end{proof}
	
	\section{Lifting with fixed ramification}\label{sec:stop}
	
	In Proposition~\ref{prop:seed} the set of ramified primes can
	still depend on $N$. We now choose a single approximation $P_N$.
	We first keep $P_N$ fixed and change the local conditions at
	finitely many additional primes. We then fix the set of primes
	and lift to every higher precision.
	
	\begin{proposition}\label{prop:stop-lift}
		Let $n\ge2$, let $\rhobar:G_K\to\GL_n(k_0)$ be continuous, and
		fix $k,\OO,\pi,\delta$ as in Proposition~\ref{prop:seed}.
		Then there exist a finite admissible set $S$ for $\rhobar,\delta$
		and a continuous representation
		\[
		\rho:G_{K,S}\longrightarrow\GL_n(\OO),\qquad
		\det\rho=\delta,\qquad \rho\bmod\pi=\rhobar\otimes_{k_0}k .
		\]
	\end{proposition}
	
	We apply Lemma~\ref{lem:window} a second time. The length $w$
	in Section~\ref{sec:diagonal} had to be chosen before $\OO$.
	Here we can choose a new length $W$ after fixing $\OO$. Our goal
	is to arrange that $\pi^{W-1}$ kills the dual Selmer group at
	length $W$. To do so we compare the Selmer and dual Selmer groups
	at two consecutive lengths, $W-1$ and $W$, and then change one
	local condition at a time.
	
	\subsection{Bounds from the compact group}
	
	Put $E=\operatorname{Frac}(\OO)$, let $\mathfrak d$ be the different
	of $E/\Qp$, and define
	\[
	T=\mathfrak{sl}_n(\OO),\qquad
	\mathcal D=\operatorname{Hom}_{\OO}(T,\mathfrak d^{-1})(1).
	\]
	For either lattice $V$ write $V_j=V/\pi^j V$, and write
	$D_j=\mathcal D_j$. The pairing
	\[
	T_j\times D_j\longrightarrow(\Qp/\Zp)(1),\qquad
	(X,f)\longmapsto
	(\Tr_{E/\Qp}\otimes 1)\bigl(\pi^{-j}f(X)\bigr)\pmod{\Zp(1)}
	\]
	identifies $D_j$ with the Cartier dual of $T_j$ by the definition
	of the inverse different. Under these pairings reduction is transpose
	to coefficient inclusion.
	
	The finite quotients in which we choose primes will vary with
	the desired precision. We use a single compact group mapping onto
	all of them, so that the cohomological bound below is independent
	of the precision.
	
	Put $J_\infty=\im(\rhobar,\delta,\epsilon_p)$. We use the compact
	group of triples in $\GL_n(\OO)\times\im\delta\times\Zp^\times$
	given by
	\[
	\mathcal G=\{(A,d',u)\mid
	(\bar A,d',u)\in J_\infty,\ \det A=d'\}.
	\]
	The triple $(A,d',u)$ acts on $T$ by conjugation by $A$ and on $\mathcal D$ by
	the contragredient action twisted by $u$.
	For any approximation $P_N$ of Proposition~\ref{prop:seed}, take
	$S$ admissible for $P_N$ and $\delta$. For $L\ge1$ we have
	\begin{equation}\label{eq:joint-quotient}
		G_{K,S}\twoheadrightarrow
		J_{N,L}:=\im(P_N,\delta,\epsilon_p\bmod\pi^L)
		\twoheadleftarrow\mathcal G .
	\end{equation}
	The right map reduces $A$ modulo $\pi^N$ and $u$ modulo
	$\pi^L$. Indeed, a matrix of determinant $d'\bmod\pi^N$
	lifts integrally with determinant $d'$ by rescaling one row.
	Conversely, choose $\gamma\in G_K$ realizing $(\bar A,d',u)$.
	The matrix $P_N(\gamma)$ differs from the prescribed one by a
	special linear matrix reducing to $I$, which is realized on
	$\ker(\rhobar,\delta,\epsilon_p)$ by Proposition~\ref{prop:seed}.
	For $1\le j\le\min(N,L)$, conjugation through $P_N\bmod\pi^j$
	gives the $G_{K,S}$-action on $T_j$. The action on $D_j$ is the
	Cartier dual action. Both actions factor through $J_{N,L}$.
	
	\begin{lemma}\label{lem:stop-bound}
		Let $\mathcal G$ act on $T$ and $\mathcal D$ as above.
		Then there exists an integer $b\ge1$, independent of $N,L$ and
		$S$, such that for both $V=T$ and $V=\mathcal D$ one has
		\[
		\pi^b H^1(\mathcal G,V_j)=0\quad(j\ge1),\qquad
		\ell H^0(\mathcal G,V_j)=\ell H^0(\mathcal G,V_b)\quad(j\ge b).
		\]
	\end{lemma}
	
	\begin{proof}
		The group $\mathcal G$ contains the normal subgroup
		$U_1=\{(A,1,1):A\in\SL_n(\OO),\ A\equiv I\bmod\pi\}$.
		On this subgroup both rational modules identify with
		$\mathfrak{gl}_n(E)/EI$ by the trace pairing and the trace-zero
		splitting in characteristic zero. Lemma~\ref{lem:diag-rational}
		in characteristic zero gives vanishing of invariants and of
		$H^1$ on $U_1$, hence on $\mathcal G$ by inflation--restriction.
		
		By Gaussian elimination, $U_1$ is generated by the finitely
		many root subgroups isomorphic to $\pi\OO$ and the diagonal
		subgroup isomorphic to
		$(1+\pi\OO)^{n-1}$. Each is topologically finitely generated,
		using the logarithm on a sufficiently small open subgroup of the
		units. The quotient $\mathcal G/U_1$ is a closed subgroup of a
		finite group times $\Zp^\times$, hence also topologically finitely
		generated. Apply Lemma~\ref{lem:bounded-linear} to $\mathcal G$
		without extra conditions and take the larger of the two bounds.
	\end{proof}
	
	\subsection{Choice of precision}
	At a new prime we shall impose one equation on Frobenius and
	allow ramification along one line. We use the functional $\alpha$
	of Lemma~\ref{lem:tame-family} and the matrix $N_\alpha=E_{12}$
	in a fixed basis. Why can we use these two particular directions
	for every pair of classes of maximal length? The restrictions of cocycles to the
	kernel of the finite quotient in \eqref{eq:joint-quotient} are
	equivariant homomorphisms. We can therefore conjugate an element
	of the kernel while keeping the local condition fixed.
	
	\begin{lemma}\label{lem:frame}
		Put $T^\vee=\Hom_{\OO}(T,\OO)$, and let
		$U_1=\ker(\SL_n(\OO)\to\SL_n(k))$ act on $T$ by conjugation
		and on $T^\vee$ by the dual action.
		Then there is an integer $B\ge0$, depending only on $\OO$ and $n$,
		such that
		\begin{equation}\label{eq:stop-frame}
			\pi^B T\subseteq\Span_{\OO}(U_1\cdot N_\alpha),\qquad
			\pi^B T^\vee\subseteq\Span_{\OO}(U_1\cdot\alpha).
		\end{equation}
	\end{lemma}
	
	\begin{proof}
		The $U_1$-module $\mathfrak{sl}_n(E)$ is irreducible.
		Indeed, a stable subspace is preserved by conjugation by
		$I+xE_{ij}$ for all $x\in\pi\OO$ and $i\ne j$. Taking the
		linear coefficient in $x$ shows that the subspace is stable
		under $[E_{ij},-]$. The matrices $E_{ij}$ with $i\ne j$ generate
		$\mathfrak{sl}_n(E)$ as a Lie algebra, so the subspace is an
		ideal. Simplicity in characteristic zero proves the assertion.
		The dual module is also irreducible. Since $N_\alpha$ and
		$\alpha$ are nonzero, the two orbits span the corresponding
		spaces over $E$. Clearing denominators in two finite spanning
		sets gives \eqref{eq:stop-frame}.
	\end{proof}
	
	With $b$ and $B$ as in Lemmas~\ref{lem:stop-bound} and~\ref{lem:frame},
	put $C=b+B+e$. Choose an integer $W>2C+1$ and put $R_0=2W-1$.
	Choose $s$ as in \eqref{eq:norm-target} and apply
	Proposition~\ref{prop:seed} with these $R_0,s$ to obtain $a_0$.
	Only now choose one approximation $P_N$ and a cyclotomic precision
	$L$ satisfying
	\begin{equation}\label{eq:stop-precisions}
		N-W+1\ge\max\{R_0,a_0\},\qquad
		L\ge\max\{N+e,s+1,3e\}.
	\end{equation}
	In particular $N\ge 2W-1$.
	Take $S$ initially to be the set of primes retained with $P_N$.
	We keep $P_N$, $J_{N,L}$ and all these integers fixed as $S$
	grows. We also keep the local families chosen at the old primes.
	
	\subsection{Counting cyclic summands of maximal length}
	For a finite $\OO$-module $F$ killed by $\pi^W$, a cyclic
	summand contributes one to $\dim_k\pi^{W-1}F$ if the summand
	has length $W$ and zero otherwise. The Greenberg--Wiles formula
	compares total lengths. To count the summands of length $W$ we
	shall subtract the formula at $W-1$ from the formula at $W$.
	This requires a justification, since the Selmer group at $W-1$
	need not be the reduction of the Selmer group at $W$.
	
	At each $v\in S$ let $Z_{j,v}\subset Z^1(K_v,T_j)$ be the
	permitted cocycles through length $j\le R_0$ and $L_{j,v}$
	their image in cohomology. The local families of
	Lemmas~\ref{lem:local-systems} and~\ref{lem:tame-family}
	contain all coboundaries at the cocycle level. By
	\eqref{eq:uniform-z-exact} their lattices give exact sequences
	\[
	0\longrightarrow Z_{i,v}\xrightarrow{\pi^j}Z_{i+j,v}
	\longrightarrow Z_{j,v}\longrightarrow0
	\qquad (i+j\le R_0).
	\]
	Define the Selmer groups
	\[
	\begin{aligned}
		A_j&=\ker\left(H^1(G_{K,S},T_j)\longrightarrow
		\bigoplus_{v\in S} H^1(K_v,T_j)/L_{j,v}\right),\\
		B_j&=\ker\left(H^1(G_{K,S},D_j)\longrightarrow
		\bigoplus_{v\in S} H^1(K_v,D_j)/L_{j,v}^{\perp}\right).
	\end{aligned}
	\]
	Here orthogonality is taken under local Tate duality and the
	conditions outside $S$ are unramified. Denote $\OO$-length by
	$\ell$.
	
	\begin{lemma}\label{lem:stop-length}
		Let $W\ge2$ and suppose the above local conditions are given
		through length $2W-1$. Then for both $F_j=A_j$ and $F_j=B_j$
		one has
		\[
		\dim_k\pi^{W-1}F_W=\ell F_W-\ell F_{W-1}.
		\]
	\end{lemma}
	
	\begin{proof}
		Let $V=T$ for $F_j=A_j$ and $V=\mathcal D$ for $F_j=B_j$.
		Write $h_j=\ell H^0(K,V_j)$. The possible failure of
		injectivity under coefficient inclusion is measured by a
		connecting map. We show that the contribution of this map
		cancels in the length calculation.
		
		\proofstep{1}{Check exactness with the local conditions}
		For $i+j\le 2W-1$ the coefficient sequence
		gives an exact segment
		\[
		0\to H^0(K,V_i)\to H^0(K,V_{i+j})\to H^0(K,V_j)
		\to F_i\to F_{i+j}\to F_j .
		\]
		To check this, first consider the map on local cohomology induced
		by $T_i\xrightarrow{\pi^j}T_{i+j}$. The inverse image of
		$L_{i+j,v}$ is $L_{i,v}$. In fact, if the image of a cocycle
		belongs to $L_{i+j,v}$ in cohomology, the image cocycle
		belongs to $Z_{i+j,v}$ since $Z_{i+j,v}$ contains every coboundary.
		The image cocycle reduces to zero at length $j$, so the assertion follows from
		the exact sequence of cocycles. For $\mathcal D$ the inverse image
		assertion follows by transposing the surjection
		$L_{i+j,v}\to L_{i,v}$. Reduction preserves the conditions on
		both sides, on the dual side by transposing the inclusion of
		coefficients on the primal side. Thus the global connecting classes,
		which map to zero under coefficient inclusion, satisfy every local
		condition. The same inverse image assertion applies to a global
		preimage of a Selmer class under coefficient inclusion, giving the
		claimed exactness.
		
		\proofstep{2}{Lift the connecting classes}
		Let $r:F_W\to F_1$ and $\iota:F_1\to F_W$ be induced by
		reduction and coefficient inclusion. The key point is that
		$\ker\iota\subseteq\im r$. Indeed, a class in $\ker\iota$ is the
		boundary of an invariant $x\in V_{W-1}$. The boundary of $x$ for
		\[
		0\to V_W\xrightarrow{\pi^{W-1}}V_{2W-1}
		\to V_{W-1}\to0
		\]
		lies in $F_W$ and reduces to the given class by naturality.
		
		\proofstep{3}{Count the summands of length $W$}
		Since $\pi^{W-1}F_W=\iota(\im r)$ and $\ker\iota\subseteq\im r$,
		we have
		\[
		\dim_k\pi^{W-1}F_W=\ell\im r-\ell\ker\iota .
		\]
		Apply the exact sequence of Step~1 first with $(i,j)=(W-1,1)$
		and then with $(i,j)=(1,W-1)$. We obtain
		\[
		\begin{aligned}
			\ell\im r&=\ell F_W-\ell F_{W-1}+h_1+h_{W-1}-h_W,\\
			\ell\ker\iota&=\phantom{\ell F_W-\ell F_{W-1}+{}}h_1+h_{W-1}-h_W .
		\end{aligned}
		\]
		Subtraction gives the result.
	\end{proof}
	
	We recall the Greenberg--Wiles formula for the two Selmer
	groups (see \cite[Theorem~2.19]{DDT} for number fields). Write
	$X^*=\Hom(X,\Qp/\Zp)$ for the Pontryagin dual of a
	finite abelian $p$-group $X$. By \eqref{eq:pair}, the annihilator of the image
	of $\bigoplus_{v\in S}L_{j,v}$ in $H^2_c(G_{K,S},T_j)$ is
	precisely $B_j$. Thus the quotient by this image is $B_j^*$.
	The compact support sequence gives
	\[
	\begin{aligned}
		0\longrightarrow A_j\longrightarrow H^1_S(T_j)
		&\longrightarrow \bigoplus_{v\in S}H^1(K_v,T_j)/L_{j,v}
		\longrightarrow B_j^*\\
		&\longrightarrow H^2_S(T_j)
		\longrightarrow\bigoplus_{v\in S}H^2(K_v,T_j)
		\longrightarrow H^0(K,D_j)^*\longrightarrow0.
	\end{aligned}
	\]
	Here we used the identification of $H^3_c(G_{K,S},T_j)$ with
	$H^0(K,D_j)^*$ and the injectivity of restriction in degree
	three \cite[Theorem~4.2.6]{LimPT}, \cite[I, Theorem~4.10(c)]{Milne}.
	
	For $G=G_{K,S}$ or $G_v$ put
	$\chi(G,T_j)=\sum_{i=0}^2(-1)^i\ell H^i(G,T_j)$, with ordinary
	invariants in degree zero. The local and global Euler characteristic
	formulas give
	\[
	\chi(G_{K,S},T_j)=\sum_{v\in S}\chi(G_v,T_j)
	\]
	by \cite[I, Theorem~2.8, Lemma~2.9, Theorem~5.1 and
	Remark~5.2(a)]{Milne}. For a function field all these Euler
	characteristics are zero. For a number field the local term
	at each infinite prime is $\ell H^0(K_v,T_j)$. Indeed, at a
	real prime the groups in degrees one and two have the same
	order since the Herbrand quotient of a finite module is one.
	Taking alternating lengths in the exact sequence gives
	\[
	\ell A_j-\ell B_j
	=\ell H^0(K,T_j)-\ell H^0(K,D_j)
	+\sum_{v\in S}\bigl(\ell L_{j,v}-\ell H^0(K_v,T_j)\bigr).
	\]
	
	Write $d=n^2-1$. By \eqref{eq:local-length} the summand at $v$
	is $j(\rank Z_v-d)$, where $Z_v$ is the lattice of permitted
	cocycles. By Lemmas~\ref{lem:local-systems}
	and~\ref{lem:tame-family} the rank is $d$ at every finite
	prime $v$ with $\ell_v\ne p$. Thus over a function field the
	sum is zero.
	
	Over a number field the remaining terms are $j[K_v:\Qp]d$
	at $v\mid p$, $j(2a_vb_v-d)$ at a real prime and $-jd$ at a
	complex prime. Here $r_2$ denotes the number of complex primes,
	and $a_v,b_v$ are the multiplicities of $1,-1$ on the chosen
	lift of complex conjugation at the real prime $v$. Since
	$\sum_{v\mid p}[K_v:\Qp]=[K:\Q]$, the sum in the formula is
	$j\kappa$ in both cases, where
	\[
	\kappa=
	\begin{cases}
		r_2d+\displaystyle\sum_{v\ {\rm real}}2a_vb_v
		& \text{if $K$ is a number field},\\
		0  & \text{if $K$ is a function field}.
	\end{cases}
	\]
	Since the global actions factor through
	$J_{N,L}$ with full image, Lemma~\ref{lem:stop-bound} gives
	stabilization of the invariant lengths. Subtracting at $W,W-1$
	and applying Lemma~\ref{lem:stop-length} yields
	\begin{equation}\label{eq:stop-balance}
		\dim_k\pi^{W-1}A_W-\dim_k\pi^{W-1}B_W=\kappa\ge0.
	\end{equation}
	
	\subsection{A finite descent}
	
	Write $A=\OO/\pi^W$. Choose generators of the inverse different
	and the Tate twist, identifying the underlying module of $D_W$
	with $\Hom_A(T_W,A)$. By \eqref{eq:stop-balance}, whenever
	$\pi^{W-1}B_W\ne0$ we can choose classes of length $W$ in both
	$A_W$ and $B_W$. We will detect the two classes at one prime
	using the fixed directions $\alpha$ and $N_\alpha$.
	
	\begin{lemma}\label{lem:stop-prime}
		With $P_N,J_{N,L},W,C$ as above, suppose $\pi^{W-1}B_W\ne0$.
		Then there exist a finite prime $q\notin S$ of norm
		$Q\equiv Q_0\bmod\pi^L$ and a choice of Frobenius $\phi$
		above $q$ such that
		\[
		P_N(\phi)=t_Q\bmod\pi^N,\qquad \delta(\phi)=1.
		\]
		The local actions on $T_{R_0},D_{R_0}$ are trivial. In the fixed
		basis the following maps are well defined and have the indicated
		images for some integers $0\le u,v\le C$.
		\[
		\begin{aligned}
			A_W&\longrightarrow A,\quad [f]\longmapsto\alpha(f(\phi)),
			&&\im=\pi^u A,\\
			B_W&\longrightarrow A,\quad [f^*]\longmapsto f^*(\phi)(N_\alpha),
			&&\im=\pi^v A .
		\end{aligned}
		\]
	\end{lemma}
	
	\begin{proof}
		Choose cocycles $f,f^*$ representing classes in $A_W,B_W$
		that remain nonzero after multiplication by $\pi^{W-1}$.
		Let $\Delta$ be the kernel of $G_{K,S}\to J_{N,L}$. We will
		vary Frobenius within a single coset of $\Delta$.
		
		\proofstep{1}{Detect each class on $\Delta$}
		For either cocycle the restriction to $\Delta$ is nonzero
		modulo $\pi^{b+1}$. Otherwise the reduced cocycle would
		descend to $J_{N,L}$. Inflation from $J_{N,L}$ to $\mathcal G$
		is injective in degree one, so Lemma~\ref{lem:stop-bound}
		would kill the reduced class by $\pi^b$. Composing reduction
		with the inclusion $V_{b+1}\to V_W$ by $\pi^{W-b-1}$ would
		then give zero after multiplying the original class by
		$\pi^{W-1}$, a contradiction.
		
		\proofstep{2}{Use the two fixed directions}
		The restrictions of $f,f^*$ to $\Delta$ are homomorphisms.
		For every $g\in U_1$, the triple $(g,1,1)$ belongs to
		$\mathcal G$. Choose $\gamma\in G_{K,S}$ with the same image in
		$J_{N,L}$ by \eqref{eq:joint-quotient}. Equivariance gives
		\[
		f(\gamma h\gamma^{-1})=g f(h)g^{-1},\qquad
		f^*(\gamma h\gamma^{-1})(X)=f^*(h)(g^{-1}Xg)
		\quad(h\in\Delta).
		\]
		In particular the twist in the second formula is trivial.
		Consider the homomorphisms
		\[
		h\longmapsto\alpha(f(h)),\qquad
		h\longmapsto f^*(h)(N_\alpha)
		\quad\text{on }\Delta .
		\]
		Both are nonzero modulo $\pi^{b+B+1}$. Indeed, if the first
		vanished, every translate of $\alpha$ would vanish on
		$f(\Delta)$ modulo $\pi^{b+B+1}$. By \eqref{eq:stop-frame} this
		would force $f(\Delta)=0$ modulo $\pi^{b+1}$, contrary to Step~1.
		The same argument with the translates of $N_\alpha$ applies
		to the second homomorphism.
		
		\proofstep{3}{Choose one Frobenius element}
		A group cannot be the union of two proper subgroups. Indeed,
		if neither subgroup contains the other, the product of an
		element in the first alone and an element in the second alone
		lies in neither. Hence some $h\in\Delta$ lies outside both kernels modulo $\pi^{b+B+1}$.
		Choose $\phi_0$ above the image of $(t_{Q_0},1,Q_0)$ in
		$J_{N,L}$, which exists by \eqref{eq:norm-target} and
		\eqref{eq:joint-quotient}. Consider the three elements
		\[
		\phi_0,\qquad h\phi_0,\qquad h^2\phi_0 .
		\]
		Since $\Delta$ acts trivially on the coefficients, the cocycle
		identity gives $f(h^i\phi_0)=i f(h)+f(\phi_0)$ and the same
		identity for $f^*$. Thus for either evaluation the three values
		form an arithmetic progression with difference of valuation
		at most $b+B$.
		Since $v_\pi(2)\le e$ and $C=b+B+e$, the three values are
		distinct modulo $\pi^{C+1}$, even when $p=2$. Each evaluation
		rules out at most one choice. At least one element therefore
		gives two nonzero evaluations modulo $\pi^{C+1}$.
		
		Apply Chebotarev in the finite image of the map recording
		both cocycles and $J_{N,L}$ in
		$(T_W\oplus D_W)\rtimes J_{N,L}$. Choose a prime $q\notin S$
		and a prime above $q$ realizing the selected element.
		The norm $Q$ thus satisfies $Q\equiv Q_0\bmod\pi^L$. By \eqref{eq:tame-precision} and
		\eqref{eq:stop-precisions}, $t_Q\equiv t_{Q_0}\bmod\pi^N$.
		The local actions on both lattices modulo $\pi^{R_0}$ are trivial,
		since $s-e\ge R_0$ and the representations are unramified there.
		The two evaluations thus descend to cohomology, and their images
		are ideals by $A$-linearity. Our choice gives the two bounds.
	\end{proof}
	
	We keep $P_N$ fixed. At $q$ we impose one equation on Frobenius
	and allow ramification in one direction. The two evaluations
	of Lemma~\ref{lem:stop-prime} measure the effect of these changes
	on the dual Selmer group.
	
	Identify local classes by evaluation on $(\phi,\tau)$. As the action
	is trivial and $Q\equiv1\bmod\pi^W$, every pair in $T_W\oplus T_W$
	occurs. The unramified condition $U$ and the condition $L_q$ of
	Lemma~\ref{lem:tame-family} are
	\[
	U=T_W\oplus0,\qquad L_q=\ker\alpha\oplus AN_\alpha.
	\]
	Put $I_q=U\cap L_q$. Evaluation on Frobenius and inertia gives
	\[
	U/I_q\xrightarrow[\alpha]{\ \sim\ } A,\qquad
	L_q/I_q\xrightarrow[\text{inertia}]{\ \sim\ } AN_\alpha.
	\]
	
	\begin{lemma}\label{lem:stop-drop}
		Let $q,u,v$ be as in Lemma~\ref{lem:stop-prime}. Let $B'_W$ be
		the dual Selmer group for $S\cup\{q\}$ with local condition
		$L_q^\perp$ at $q$ and the original conditions at all other
		primes. Then
		\[
		\ell B'_W\le\ell B_W-(W-u-v)<\ell B_W .
		\]
	\end{lemma}
	
	\begin{proof}
		We compare the two groups through their intersection. The
		dual class detected in Lemma~\ref{lem:stop-prime} gives a loss
		of length $W-v$, while the Selmer class bounds any gain by $u$.
		
		Regard both groups as subgroups of $H^1(G_{K,S\cup\{q\}},D_W)$
		and put $B_{\cap}=B_W\cap B'_W$. The old condition at $q$ is
		$U^\perp$. Indeed, unramified subgroups are exact annihilators
		and classes trivial on inertia at $q$ descend to $G_{K,S}$.
		
		\proofstep{1}{Compute the loss}
		A class $[f^*]\in B_W$ already annihilates $I_q$. Membership
		in $B_{\cap}$ therefore amounts to annihilating $AN_\alpha$.
		Pull $[f^*]$ back along $A\to T_W$, $1\mapsto N_\alpha$.
		The pullback is unramified, so the local pairing with the
		unramified summand of $H^1(K_q,A)$ vanishes. By local duality
		the pairing with the inertia summand vanishes as well exactly
		when the pullback is zero. The Frobenius value of the pullback
		is $f^*(\phi)(N_\alpha)$ under the chosen identification of
		the dual of $A$ with $A$. Thus
		\[
		\ell(B_W/B_{\cap})=\ell(\pi^v A)=W-v.
		\]
		
		\proofstep{2}{Bound the gain}
		Local pairing gives an injection
		\[
		B'_W/B_{\cap}\hookrightarrow
		\Hom(U/I_q,\Qp/\Zp).
		\]
		Indeed, the new classes annihilate $I_q$, and the kernel before
		passage to the quotient consists precisely of those annihilating
		$U$. By global reciprocity the image annihilates the localization
		of $A_W$ in $U/I_q$, since at every other prime the local
		conditions are orthogonal. This localization is $\pi^u A$.
		Hence $\ell(B'_W/B_{\cap})\le\ell(A/\pi^u A)=u$. Subtracting gives
		the assertion, since $u+v\le2C<W$.
	\end{proof}
	
	At $q$ use the family of Lemma~\ref{lem:tame-family} through
	$(t_Q,I)$. This pair lifts $P_N|_{G_q}$ and
	$a_{\rm aux}(R_0,s)\le a_0$. Thus we may enlarge $S$ without
	changing $P_N$, $J_{N,L}$, the old local families or any of
	the bounds. Whenever $\pi^{W-1}B_W\ne0$,
	Lemmas~\ref{lem:stop-prime} and~\ref{lem:stop-drop} decrease
	$\ell B_W$ by at least $W-2C>0$. After finitely many steps,
	\begin{equation}\label{eq:stop-killed}
		\pi^{W-1}B_W=0.
	\end{equation}
	
	\subsection{Proof of Theorem~\ref{thm:main}}
	
	\begin{proof}[Proof of Proposition~\ref{prop:stop-lift}]
		We now use \eqref{eq:stop-killed} at every higher precision.
		The point is that both the coefficient action and the local
		conditions defining $B_W$ depend only on data that will remain
		fixed throughout the induction.
		
		\proofstep{1}{Gain one coefficient without enlarging $S$}
		Fix the set $S$ just constructed. Suppose given a representation
		$P_m$ at height $m\ge N$, with determinant $\delta\bmod\pi^m$,
		agreeing with $P_N$ modulo $\pi^{R_0}$ and locally equal to the
		reduction of a member $\sigma_v$ of each chosen family. These
		conditions hold at $m=N$. Put $a=m-W+1$, so
		$a\ge\max(R_0,a_0)$ and $2a\ge m+1$ by
		\eqref{eq:stop-precisions}.
		
		Consider the problem of lifting $P_m\bmod\pi^a$ to height $m+1$
		with determinant $\delta\bmod\pi^{m+1}$ and local targets
		$\sigma_v\bmod\pi^{m+1}$. The lifting kernel is $T_W$, with the action
		given by $P_N\bmod\pi^W$. By Lemma~\ref{lem:window} and
		\eqref{eq:stop-killed} the compactly supported obstruction pairs
		trivially with $B_W$. Compact Poitou--Tate duality
		\cite[Theorem~4.2.6]{LimPT} therefore gives \eqref{eq:correction}
		with the conditions $L_{W,v}$. Correcting the global section as
		there, we obtain a homomorphism whose local discrepancies are
		cocycles in $Z_{W,v}$, since these contain all coboundaries.
		More explicitly, let $P_{m+1}$ denote the corrected homomorphism
		and write
		\[
		\sigma_v(g)P_{m+1}(g)^{-1}
		\equiv I+\pi^a z_v(g)\pmod{\pi^{m+1}}
		\qquad (g\in G_v).
		\]
		Since $a\ge a_0$, \eqref{eq:family} realizes $-z_v$ by a change
		of $\sigma_v$ within the chosen family. The new local lift
		agrees with $P_{m+1}$ through height $m+1$, and
		\[
		P_{m+1}\equiv P_m\pmod{\pi^{m-W+1}}.
		\]
		Since $a\ge R_0$, both $P_m\bmod\pi^{R_0}$ and the local
		conditions through length $R_0$ are unchanged. In particular
		\eqref{eq:stop-killed} still holds, so we can repeat the argument.
		
		\proofstep{2}{Pass to the limit}
		For each $j\ge1$ the reduction modulo $\pi^j$ is constant once
		$m\ge\max(N,j+W-1)$. The stable reductions are compatible and
		continuous. Taking the inverse limit of the stable reductions
		gives a continuous representation of $G_{K,S}$ with determinant
		$\delta$.
	\end{proof}
	
	\begin{proof}[Proof of Theorem~\ref{thm:main}]
		For $n=1$ take the Teichm\"uller lift. For $n\ge2$ inflate
		the representation of Proposition~\ref{prop:stop-lift} to $G_K$.
		The resulting lift is unramified outside $S$, has coefficients in the ring of
		integers of the finite extension $\Frac\OO$ of $W(k_0)[1/p]$,
		and reduces to $\rhobar\otimes_{k_0}k$.
	\end{proof}
	
	\begingroup
	\renewcommand{\addcontentsline}[3]{}
	\section*{Declaration of generative AI use}
	\small
The author began studying this lifting problem in~2021 and
has led the research throughout. The initial idea for the
proof grew out of several examples that the author has
studied over the years. Drawing on these examples and earlier
research notes, the author formulated the general conjecture,
determined the scope and direction of the research and
identified the principal mathematical obstacles to be overcome.

It was only in August~2026, several years after initiating
this research, that the author began using ChatGPT as a research
assistant. Under the author's direction, these models provided assistance in developing proof strategies, devising mathematical
constructions, correcting errors and formalizing
and verifying the results of the paper in Lean
(Section~\ref{sec:lean}). The author guided the development
of the arguments, evaluated the proposed approaches and
repeatedly asked the models to scrutinize the proofs for
gaps and errors.

Several technical ideas first emerged in the models' responses.
The author assessed their mathematical relevance and decided
which of them to pursue further, including the direct
construction of a lift with large congruence image at finite
level (Sections~\ref{sec:move} and~\ref{sec:bootstrap}).
The models also assisted the author in deriving the obstruction
identity in Lemma~\ref{lem:window}, developing the diagonal
inertia argument in Sections~\ref{sec:diagonal}
and~\ref{sec:mixed}, and proving the strict decrease in the
length of the dual Selmer group in Lemma~\ref{lem:stop-drop}.

Over this project, the author explored several
approaches that ultimately proved unsuccessful, encountered
counterexamples to intermediate claims, revised the proof
strategy several times and eventually rewrote the entire
manuscript. The author retained responsibility for the
mathematical direction and all research decisions throughout
the project and takes full responsibility for the contents
of the paper.

	\endgroup

\end{document}